\documentclass{article}
\usepackage{graphicx} 
\usepackage[dvipsnames]{xcolor}
\usepackage{amsmath, amssymb, amsthm}
\usepackage{tikz} 
\usepackage{authblk}
\usepackage{float}
\usepackage{caption}
\usepackage{newfloat}
\usepackage{url}
\usepackage{pgfplots}
\makeatother
\pgfplotsset{compat=1.17}
\newcommand{\coderepo}{\url{https://github.com/nisa-sage/jumping/}}

\title{Minimum distance of weighted Reed--Muller codes on grids and codes on degenerate tori}
\author{Nisa Sar{\i}g\"oll\"u, Mesut {\c{S}}ahin and O{\u{g}}uz Yayla}
\date{}

\newtheorem{theorem}{Theorem}[section]
\newtheorem*{maintheorem}{Main Theorem}
\newtheorem{lemma}[theorem]{Lemma}
\newtheorem{proposition}[theorem]{Proposition}
\newtheorem{corollary}[theorem]{Corollary}
\theoremstyle{definition}

\newtheorem{definition}[theorem]{Definition}
\newtheorem{example}[theorem]{Example}
\newtheorem{remark}[theorem]{Remark}

\begin{document}

\maketitle
\begin{abstract}
Let $A_1, A_2 \subseteq \mathbb{F}_q$ be nonempty sets of sizes $d_1$ and
$d_2$, and let $w_1 \le w_2$ be positive integers. We study the weighted
Reed--Muller codes obtained by evaluating the polynomials of weighted degree at
most $\alpha$ on the grid $A_1 \times A_2$. They include the affine cartesian
codes and, when $A_1$ and $A_2$ are subgroups of $\mathbb{F}_q^*$, the codes on
degenerate tori in the weighted projective plane $\mathbb{P}(1,w_1,w_2)$ studied
by \c{S}ahin and Yayla. By a result of Geil and Thomsen, the minimum distance
of these codes is the minimum of $(d_1-a_1)(d_2-a_2)$ over the lattice points
of a reduced polygon $\operatorname{Red}(\alpha)$. This minimum is known for
large degrees, for degenerate tori with $w_1 = 1$, and under integrality
conditions; in general it may be attained at an interior point of the boundary
of $\operatorname{Red}(\alpha)$. We describe it for all parameters.
First, we obtain closed formulas in several explicit ranges of the parameters.
In general, we introduce jumping points, the rows at which the boundary of
$\operatorname{Red}(\alpha)$ makes a step of length
$\lfloor w_2/w_1 \rfloor + 1$, characterize them by congruences, and show that
the minimum distance is attained among at most $2\min\{k_2, w_1 - k_2\} + 2$
explicit candidates, where $k_2$ is the remainder of $w_2$ modulo $w_1$; this
number does not depend on the degree $\alpha$. A reduction to coprime weights
then gives, for all weights and degrees, a closed formula or an explicit set
of candidates of bounded size. The formula is closed whenever
$k_2 \in \{g, w_1 - g\}$, where $g = \gcd(w_1, w_2)$, in particular whenever
$w_1/g \le 3$.
\end{abstract}

\noindent\textbf{Keywords:} weighted Reed--Muller codes, grids, affine
cartesian codes, degenerate tori, weighted projective plane, minimum distance,
footprint bound, lattice points.

\noindent\textbf{Mathematics Subject Classification (2020):} 94B27, 11T71,
14G50, 14M25, 13P10.

\section{Introduction}\label{sec:intro}

Determining the fundamental parameters of an evaluation code, namely its
length $N$, its dimension $K$ and its minimum distance $d_{\min}$, is a central
problem in algebraic coding theory. While the length and the dimension can
often be obtained using Hilbert functions or Gr\"obner basis techniques,
computing the exact minimum distance remains a challenging task.

In this paper we study evaluation codes on grids. Let
$A_1, A_2 \subseteq \mathbb{F}_q$ be nonempty sets with $d_i := |A_i|$, let
$1 \le w_1 \le w_2$ be integers, and let $\alpha \ge 0$. The \emph{weighted
Reed--Muller code} $C_{\alpha,Y}$ on the grid $Y := A_1 \times A_2$ is obtained
by evaluating at the points of $Y$ the polynomials in $\mathbb{F}_q[x_1, x_2]$
of weighted degree at most $\alpha$, where the monomial $x_1^{a_1} x_2^{a_2}$
has weighted degree $w_1 a_1 + w_2 a_2$ (Section~\ref{sec:prelim}). Weighted
Reed--Muller codes were introduced by
S{\o}rensen~\cite{sorensen1992weighted} for $A_1 = A_2 = \mathbb{F}_q$, and
were studied on grids by Geil and Thomsen~\cite{geil2013weighted}. For
$w_1 = w_2 = 1$ they are the affine cartesian codes, whose basic parameters
were determined by L\'opez, Renter\'ia-M\'arquez and
Villarreal~\cite{lopez}.

Our motivation comes from codes on weighted projective planes. If $A_i$ is the
subgroup of $\mathbb{F}_q^*$ of order $d_i = (q-1)/\gcd(q-1, w_i)$, then, after
setting $x_0 = 1$, the grid $Y$ is the \emph{degenerate torus}
$Y_Q \subset \mathbb{P}(1,w_1,w_2)$ in the sense of~\cite{sahin2024codes} (see
also~\cite[Definition~4.1]{lopez}), and $C_{\alpha,Y}$ is the code obtained by
evaluating the homogeneous polynomials of degree $\alpha$ at the points of
$Y_Q$ (Section~\ref{sec:torus}). \c{S}ahin and Yayla studied codes on subgroups
of tori embedded in weighted projective spaces and determined their
dimension~\cite{sahin2024codes}. On $\mathbb{P}(1, w_1, w_2)$ they determined
the minimum distance for $w_1 = 1$, and for large degrees for all
weights~\cite[Theorems~5.1 and~5.3]{sahin2024codes}; they also observed that
for $w_1 > 1$ and small degrees the problem is harder, since the relevant
extremum may be attained at an interior
point~\cite[Remark~5.2]{sahin2024codes}.

Several related families of codes have been studied. Nardi introduced
projective toric codes and gave a lower bound for their minimum distance by a
footprint argument~\cite{nardi2022projective}. \c{C}ak\i ro\u{g}lu, Nardi and
\c{S}ahin studied weighted projective Reed--Muller codes on
$\mathbb{P}(1,a,b)$, obtained by evaluating at all $\mathbb{F}_q$-rational
points, and determined their dimension and, in most cases, their minimum
distance~\cite{cakiroglu2025codes}. Dias and Neves studied evaluation codes on
the torus of a weighted projective space~\cite{dias2015codes}. \c{S}ahin showed
that the vanishing ideal of a subgroup of the torus of a toric variety is a
lattice ideal, and computed the parameters of codes on subgroups of the torus
of Hirzebruch surfaces~\cite{sahin2023rational}; their minimum distance is
obtained from a minimization problem of the type studied here, with weights
$(1, \ell)$, under an assumption corresponding to the hypothesis of
Theorem~\ref{thm:monotone}.

The minimum distance of $C_{\alpha,Y}$ is governed by a lattice minimization
problem. The code is spanned by the evaluations of the monomials
$x_1^{a_1} x_2^{a_2}$ whose exponents form the downward closed set (see Proposition~\ref{prop:reduction})
\[
  \operatorname{Red}(\alpha) = \bigl\{ (a_1, a_2) \in \mathbb{Z}_{\ge 0}^2 \ :\
  a_i \le d_i - 1,\ w_1 a_1 + w_2 a_2 \le \alpha \bigr\},
\]
and
\[
  d_{\min}(C_{\alpha,Y}) = \min_{(a_1,a_2) \in \operatorname{Red}(\alpha)} (d_1 - a_1)(d_2 - a_2).
\] This formula is due to Geil and
Thomsen~\cite[Proposition~4]{geil2013weighted} (see
also~\cite[Proposition~2.3]{carvalho2013second}
and~\cite[Theorem~3.9(iii)]{camps2020polar}); it rests on the footprint
bound~\cite{geil2000footprints} and on explicit codewords. In two variables,
Geil and Thomsen gave bounds for this minimum that are exact under integrality
conditions~\cite[Proposition~9]{geil2013weighted}.
A similar minimization problem appears in~\cite{cakiroglu2025codes} for the weighted
projective plane, where the corresponding box $\{0, \dots, q-1\}^2$ is a square.
If $d_1 = d_2$, as for this square box, the hypothesis
$d_1 \le \lfloor w_2/w_1 \rfloor d_2$ of Theorem~\ref{thm:monotone} always holds,
so the difficulties addressed in Section~\ref{sec:jumping} arise only for
rectangular boxes.

For $d_1 \ne d_2$ the box
$\{0, \dots, d_1 - 1\} \times \{0, \dots, d_2 - 1\}$ is a rectangle,
and the minimum of $L(a_1,a_2) = (d_1 - a_1)(d_2 - a_2)$ may be attained at an interior point of
the boundary of $\operatorname{Red}(\alpha)$, as observed
in~\cite[Remark~5.2]{sahin2024codes} for degenerate tori. Our contribution is an
explicit description of the minimum for all grids, all integer weights and all
degrees, without integrality conditions (Main Theorem below): by closed
formulas in many cases, and in general by a small, explicitly given set of
candidates whose number does not depend on $\alpha$. In particular, this
settles the case of small degrees and $w_1 > 1$ left open
in~\cite{sahin2024codes}. For degenerate tori with $w_1 = 1$ our method gives a
different proof of~\cite[Theorem~5.1]{sahin2024codes}
(Corollary~\ref{cor:w1-one}).
Our main results are the following.

\begin{enumerate}
  \item \emph{Closed formulas.} For large degrees $\alpha \ge w_1(d_1 - 1)$ the
  minimum distance is $1$ or $d_2 - \lfloor (\alpha - w_1(d_1-1))/w_2 \rfloor$
  (Proposition~\ref{prop:trivial} and Theorem~\ref{thm:large}; see
  also~\cite[Theorem~5.3]{sahin2024codes}). For small
  degrees, we obtain closed formulas whenever
  $d_1 \le \lfloor w_2/w_1 \rfloor\, d_2$ (Theorem~\ref{thm:monotone}), and under
  further explicit conditions (Theorems~\ref{thm:upward} and~\ref{thm:endpoint} and Corollary~\ref{thm:endpoints-on-line}).
  
  \item \emph{Jumping points.} In the remaining cases we describe the rows
  at which the boundary of $\operatorname{Red}(\alpha)$ makes a step of length
  $\lfloor w_2/w_1 \rfloor + 1$, which we call
  \emph{jumping points}, by explicit congruences. We show that the minimum
  distance is attained among at most $2\min\{k_2,\, w_1 - k_2\} + 2$ explicitly
  given candidates, where $k_2 = w_2 - \lfloor w_2/w_1 \rfloor w_1$; this number
  depends only on the weights, not on $\alpha$
  (Theorems~\ref{thm:candidates}, \ref{thm:periodic} and~\ref{thm:natural-slope},
  Corollary~\ref{cor:min-candidates}). Together with
  Proposition~\ref{prop:reduction}, this also yields explicit codewords of
  minimum weight.

  \item \emph{Arbitrary weights.} If $g = \gcd(w_1, w_2) > 1$,
  Lemma~\ref{lem:gcd} reduces the problem to the coprime weights
  $(w_1/g, w_2/g)$ on the same grid. After this reduction, either
  $w_1 = 1$, which is settled by Proposition~\ref{prop:w1-one-general}, or
  $w_1 \ge 2$, which is settled by Section~\ref{sec:jumping}. Hence
  $d_{\min}(C_{\alpha,Y})$ is described for all parameters
  (Main Theorem below). Moreover, if $k_2 \in \{g, w_1 - g\}$, we
  obtain a closed formula (Theorem~\ref{thm:k2-closed}).
\end{enumerate}

Our main result describes the minimum distance for all parameters by closed
formulas or by explicit candidate sets.

\begin{maintheorem}
Let $q$ be a prime power, let $A_1, A_2 \subseteq \mathbb{F}_q$ be nonempty
sets with $d_i := |A_i|$ and $Y := A_1 \times A_2$, and let
$1 \le w_1 \le w_2$ and $\alpha \ge 0$ be integers. Let
$T := w_1(d_1 - 1) + w_2(d_2 - 1)$, $B := \min\{d_2 - 1, \lfloor \alpha/w_2
\rfloor\}$, $g := \gcd(w_1, w_2)$, $w_i' := w_i/g$ and
$\alpha' := \lfloor \alpha/g \rfloor$. For $0 \le a_2 \le B$, let
$\widetilde L(a_2) := \bigl(d_1 - \lfloor (\alpha - w_2 a_2)/w_1 \rfloor\bigr)
(d_2 - a_2)$. For $\alpha < w_1(d_1 - 1)$, the only case in which
$\widetilde L$ is used, we have $\lfloor (\alpha - w_2 a_2)/w_1 \rfloor \le
d_1 - 1$, so $\widetilde L(a_2)$ is the value of $L$ at the right-most point of
the row $a_2$ of $\operatorname{Red}(\alpha)$.
\begin{enumerate}
  \item[\textup{(a)}] If $\alpha \ge T$, then $d_{\min}(C_{\alpha,Y}) = 1$.
  \item[\textup{(b)}] If $w_1(d_1 - 1) \le \alpha < T$, then
  $d_{\min}(C_{\alpha,Y}) = d_2 - \lfloor (\alpha - w_1(d_1-1))/w_2 \rfloor$.
  \item[\textup{(c)}] If $\alpha < w_1(d_1 - 1)$ and either $B = 0$ or
  $w_1 \mid w_2$, then
  $d_{\min}(C_{\alpha,Y}) = \min\{\widetilde L(0), \widetilde L(B)\}$.
  \item[\textup{(d)}] If $\alpha < w_1(d_1 - 1)$, $B \ge 1$ and
  $w_1 \nmid w_2$, let $k_2'$ be the remainder of $w_2'$ modulo $w_1'$. Then
  $d_{\min}(C_{\alpha,Y}) = \min_{a_2 \in \mathcal{C}} \widetilde L(a_2)$
  for an explicit set $\mathcal{C} \subseteq \{0, \dots, B\}$ with at most
  $2 \min\{k_2', w_1' - k_2'\} + 2$ elements, given in
  Corollary~\ref{cor:min-candidates} applied to $(w_1', w_2', \alpha')$:
  besides $0$ and $B$, it consists of the predecessors $j - 1$ of the jumping
  points $j$ with $j - 1 < w_1'$ or $j - 1 > B - w_1'$ if
  $k_2' \le w_1' - k_2'$, and of the rows $j$ that are not jumping points with
  $j \le w_1'$ or $j > B - w_1'$ otherwise. If
  $k_2' \in \{1, w_1' - 1\}$ (equivalently, $k_2 \in \{g, w_1 - g\}$, where
  $k_2$ is the remainder of $w_2$ modulo $w_1$), then $d_{\min}(C_{\alpha,Y})$ is given by the closed formula
  of Theorem~\ref{thm:k2-closed} applied to $(w_1', w_2', \alpha')$.
\end{enumerate}
\end{maintheorem}

The proof is given at the end of Section~\ref{sec:jumping}.

The paper is organized as follows. Section~\ref{sec:prelim} recalls weighted
Reed--Muller codes on grids, the footprint of the vanishing ideal of a grid and
the reduction to the lattice problem, and explains the relation with
degenerate tori in weighted projective planes. In Section~\ref{sec:cases} we treat the large degrees and the cases in which the minimum is attained at an endpoint. Section~\ref{sec:jumping} is devoted to jumping points and ends with the proof of the Main Theorem. Section~\ref{sec:conclusion} contains concluding remarks. SageMath code implementing these results is available at~\coderepo.

% ==================================================================

\section{Preliminaries}\label{sec:prelim}

Let $q$ be a prime power, $\mathbb{F}_q$ the finite field with $q$ elements and
$\overline{\mathbb{F}}_q$ its algebraic closure.

\subsection{Weighted Reed--Muller codes on grids}\label{sec:grid}

Let $A_1, A_2 \subseteq \mathbb{F}_q$ be nonempty sets, and put
$d_i := |A_i|$. The \emph{grid}
\[
  Y := A_1 \times A_2 \ \subseteq\ \mathbb{F}_q^2
\]
has $N := d_1 d_2$ points, which we write $Y = \{P_1, \dots, P_N\}$. Let
$w_1, w_2$ be positive integers. Exchanging the roles of the two coordinates
if necessary, we assume throughout that $w_1 \le w_2$. The \emph{weighted
degree} of a monomial $x_1^{a_1} x_2^{a_2}$ is $w_1 a_1 + w_2 a_2$, and the
weighted degree of a nonzero polynomial is the largest weighted degree of its
monomials. We write $S := \mathbb{F}_q[x_1, x_2]$ and, for an integer
$\alpha \ge 0$, we denote by $S_{\le \alpha}$ the space of polynomials of
weighted degree at most $\alpha$; it is spanned by the monomials
$x_1^{a_1} x_2^{a_2}$ with $w_1 a_1 + w_2 a_2 \le \alpha$. The \emph{weighted
Reed--Muller code} $C_{\alpha,Y}$ of degree $\alpha$ on $Y$ is the image of the
evaluation map
\[
  \operatorname{ev}_\alpha : S_{\le \alpha} \to \mathbb{F}_q^N, \qquad
  f \mapsto \bigl(f(P_1), \dots, f(P_N)\bigr)
\]
(see~\cite{sorensen1992weighted} and~\cite[Definition~6]{geil2013weighted}).
Its length is $N = d_1 d_2$. For a codeword $\operatorname{ev}_\alpha(f)$ we denote by $\operatorname{wt}(f)$ its
Hamming weight, that is, the number of points of $Y$ at which $f$ does not
vanish. Rational weights lead to the same codes: after multiplication by a
common denominator $D$, a condition $w_1 a_1 + w_2 a_2 \le u$ with
$w_1, w_2, u \in \mathbb{Q}_{>0}$ becomes a condition with integer weights and
$\alpha = \lfloor D u \rfloor$.

\subsection{The vanishing ideal and its footprint}\label{sec:footprint}

Define
\[
  f_1 := \prod_{\gamma \in A_1} (x_1 - \gamma), \qquad
  f_2 := \prod_{\gamma \in A_2} (x_2 - \gamma).
\]
These polynomials vanish on $Y$, and for every monomial order their leading
monomials are $x_1^{d_1}$ and $x_2^{d_2}$, which are relatively prime, so
$\{f_1, f_2\}$ is a Gr\"obner basis of the ideal it generates. The vanishing
ideal of $Y$ is
\[
  I(Y) = \langle f_1, f_2 \rangle
\]
(see~\cite[Lemma~2.3]{lopez}). Indeed, let $f \in S$ vanish on $Y$, and let
$\rho$ be the remainder of $f$ modulo $\{f_1, f_2\}$. Then $\rho$ vanishes on
$Y$ and has degree less than $d_i$ in $x_i$. For each fixed $x_1 \in A_1$, the
polynomial $\rho(x_1, x_2) \in \mathbb{F}_q[x_2]$ has degree less than $d_2$
and $d_2$ roots, so its coefficients, which are polynomials of degree less than
$d_1$ in $x_1$, vanish on $A_1$ and are therefore zero
(cf.~\cite[Lemma~2.2(c)]{lopez}). Hence $\rho = 0$. In particular,
$\{f_1, f_2\}$ is a Gr\"obner basis of $I(Y)$, and the initial ideal is
$\langle x_1^{d_1}, x_2^{d_2} \rangle$ for every monomial order.

The \emph{footprint} $\Delta(I(Y))$ is the set of monomials that are not
divisible by any leading monomial of an element of $I(Y)$; it gives a basis of
$S / I(Y)$. Thus $x_1^{m_1} x_2^{m_2} \in \Delta(I(Y))$ if and only
if $0 \le m_1 < d_1$ and $0 \le m_2 < d_2$.

Following~\cite{nardi2022projective, cakiroglu2023algebraic}, a degree $\alpha$
gives the \emph{reduced lattice polygon}
\[
  \operatorname{Red}(\alpha) := \bigl\{\, (a_1, a_2) \in \mathbb{Z}_{\ge 0}^2 \ :\
  a_1 \le d_1 - 1,\ a_2 \le d_2 - 1,\ w_1 a_1 + w_2 a_2 \le \alpha \,\bigr\}.
\]
Its points are the exponents of the monomials of weighted degree at most
$\alpha$ in the footprint. For
$a = (a_1, a_2)$ with $0 \le a_i \le d_i - 1$, in particular for
$a \in \operatorname{Red}(\alpha)$, we put
\[
  L(a) := (d_1 - a_1)(d_2 - a_2),
\]
the number of monomials $x_1^{b_1} x_2^{b_2}$ with $0 \le b_i \le d_i - 1$ that
are divisible by $x_1^{a_1} x_2^{a_2}$.

\subsection{Reduction to a lattice minimization problem}\label{sec:reduction}

\begin{remark}\label{rem:parameters}
The code $C_{\alpha,Y}$ has length $N = |Y| = d_1 d_2$, and the kernel of
$\operatorname{ev}_\alpha$ is $I(Y) \cap S_{\le \alpha}$. The evaluations of
the monomials $x_1^{a_1} x_2^{a_2}$ with $a \in \operatorname{Red}(\alpha)$
span $C_{\alpha,Y}$: since $f_i$ is a monic polynomial in $x_i$ alone, division
by $\{f_1, f_2\}$ does not increase the weighted degree, and the remainder is a
linear combination of footprint monomials. These evaluations are linearly
independent, since no nonzero linear combination of footprint monomials belongs
to $I(Y)$. Hence the dimension of the code is
$K = |\operatorname{Red}(\alpha)|$.
\end{remark}

\begin{proposition}[{\cite[Proposition~4]{geil2013weighted}; see also \cite[Proposition~2.3]{carvalho2013second}, \cite[Theorem~3.9(iii)]{camps2020polar}}]\label{prop:reduction}
Write $A_1 = \{\gamma_1, \dots, \gamma_{d_1}\}$ and
$A_2 = \{\delta_1, \dots, \delta_{d_2}\}$, and let
$a = (a_1, a_2) \in \operatorname{Red}(\alpha)$. The polynomial
\[
  h_a := \prod_{i=1}^{a_1} (x_1 - \gamma_i) \prod_{j=1}^{a_2} (x_2 - \delta_j)
  \ \in\ S_{\le \alpha}
\]
has leading monomial $x_1^{a_1} x_2^{a_2}$ with respect to every monomial
order, does not belong to $I(Y)$, and the corresponding codeword has weight
$\operatorname{wt}(h_a) = L(a)$. Moreover,
\[
  d_{\min}(C_{\alpha,Y}) = \min_{a \in \operatorname{Red}(\alpha)} L(a),
\]
that is, the minimum distance of the code $C_{\alpha,Y}$ is given by a
discrete lattice minimization problem.
\end{proposition}

\subsection{Degenerate tori in weighted projective planes}\label{sec:torus}

The weighted projective plane $\mathbb{P}(1, w_1, w_2)$ is the quotient
$(\overline{\mathbb{F}}_q^{\,3} \setminus \{(0,0,0)\})/\overline{\mathbb{F}}_q^{\,*}$
under the weighted equivalence relation
\[
  (x_0, x_1, x_2) \sim (\gamma x_0,\ \gamma^{w_1} x_1,\ \gamma^{w_2} x_2),
  \qquad \gamma \in \overline{\mathbb{F}}_q^{\,*}
\]
(see~\cite{dolgachev}). The set of $\mathbb{F}_q$-rational points consists of the
equivalence classes having a representative with coordinates in
$\mathbb{F}_q$~\cite{perret}. The homogeneous coordinate ring of
$\mathbb{P}(1,w_1,w_2)$ is the polynomial ring
$R = \mathbb{F}_q[x_0, x_1, x_2]$ graded by $\deg x_0 = 1$, $\deg x_1 = w_1$ and
$\deg x_2 = w_2$ (see~\cite{cox, dolgachev}); we denote by $R_\alpha$ the space
spanned by the monomials of degree $\alpha$.

Every point with $x_0 \ne 0$ has a unique representative of the form
$(1, x_1, x_2)$: if $(1, y_1, y_2) = (\gamma, \gamma^{w_1} x_1, \gamma^{w_2} x_2)$,
then $\gamma = 1$, and hence $(y_1, y_2) = (x_1, x_2)$. We may therefore
identify the grid $Y$ with the set
$\{[1 : x_1 : x_2] : x_1 \in A_1,\ x_2 \in A_2\}$ of $\mathbb{F}_q$-rational
points of $\mathbb{P}(1, w_1, w_2)$. Setting $x_0 = 1$ gives an isomorphism of
vector spaces $R_\alpha \to S_{\le \alpha}$, whose inverse maps
$x_1^{a_1} x_2^{a_2}$ to the monomial
$x_0^{\alpha - w_1 a_1 - w_2 a_2} x_1^{a_1} x_2^{a_2}$ of degree $\alpha$.
Hence $C_{\alpha,Y}$ is also the code obtained by evaluating the homogeneous
polynomials of degree $\alpha$ at the points of $Y$, with the representatives
$(1, x_1, x_2)$.

For $i = 1, 2$, set
\[
  e_i := \gcd(q - 1, w_i), \qquad d_i := \frac{q - 1}{e_i},
\]
and let $G_i := \{\, t^{e_i} : t \in \mathbb{F}_q^* \,\}$ be the subgroup of
$\mathbb{F}_q^*$ of order $d_i$. The \emph{degenerate torus} is
\[
  Y_Q := \bigl\{\, [1 : t_1^{e_1} : t_2^{e_2}] \ :\ t_1, t_2 \in \mathbb{F}_q^* \,\bigr\}
  \ \subset\ \mathbb{P}(1, w_1, w_2)(\mathbb{F}_q).
\]
The notation follows~\cite{sahin2024codes}, where
$Y_Q = \{[t_0 : t_1^{w_1} : t_2^{w_2}] : t_0, t_1, t_2 \in \mathbb{F}_q^*\}$ is
the subgroup of the torus defined by the matrix $Q = \operatorname{diag}(1, w_1,
w_2)$. The two descriptions agree, since
$[t_0 : t_1^{w_1} : t_2^{w_2}] = [1 : (t_1/t_0)^{w_1} : (t_2/t_0)^{w_2}]$ and the
maps $t \mapsto t^{w_i}$ and $t \mapsto t^{e_i}$ have the same image, the
subgroup of $\mathbb{F}_q^*$ of order $d_i$. Thus $Y_Q$ is the grid
$G_1 \times G_2$, and $C_{\alpha,Y_Q}$ is the code studied
in~\cite{sahin2024codes}. In this case $f_i = x_i^{d_i} - 1$, and the
homogeneous vanishing ideal of $Y_Q$ is the binomial ideal
\[
  \langle\, x_1^{d_1} - x_0^{d_1 w_1},\ x_2^{d_2} - x_0^{d_2 w_2} \,\rangle
  \ \subseteq\ R
\]
(see~\cite[Proposition~3.3 and the proof of Theorem~4.1]{sahin2024codes}); more
generally, the vanishing ideal of a subgroup of the torus of a toric variety is
a lattice ideal~\cite[Lemma~4.2]{sahin2023rational}.

\begin{remark}\label{rem:arbitrary}
\begin{enumerate}
  \item If $H_1, H_2 \le \mathbb{F}_q^*$ are arbitrary subgroups of orders
  $d_1, d_2$, then the grid $H_1 \times H_2$ is a subgroup of the torus of
  $\mathbb{P}(1,w_1,w_2)$. In the terminology
  of~\cite[Definition~4.1]{lopez}, it is the degenerate torus of type
  $\bigl((q-1)/d_1, (q-1)/d_2\bigr)$, and $Y_Q$ is the case of type
  $(e_1, e_2)$.
  \item The polynomial $f_i$ is a binomial if and only if $A_i$ is a coset of a
  subgroup of $\mathbb{F}_q^*$, possibly together with $0$: if
  $x_i^{d_i} - c$ has $d_i$ distinct roots in $\mathbb{F}_q$, these roots form a
  coset of the subgroup of order $d_i$, and a binomial with distinct roots and
  zero constant term is of the form $x_i(x_i^{d_i - 1} - c)$. Hence for a
  general grid the vanishing ideal is not a binomial ideal. The results of this
  paper use only that the leading monomials of $f_1$ and $f_2$ are
  $x_1^{d_1}$ and $x_2^{d_2}$.
  \item For $w_1 = w_2 = 1$, the code $C_{\alpha,Y}$ is the affine cartesian
  code of degree $\alpha$ on $A_1 \times A_2$ in the sense of~\cite{lopez}, and
  the Main Theorem agrees with~\cite[Theorem~3.8]{lopez} for $n = 2$.
  \item The results of Sections~\ref{sec:cases} and~\ref{sec:jumping} are
  statements about the integers $d_1, d_2, w_1, w_2$ and $\alpha$: they solve
  the lattice problem of determining
  $\min_{a \in \operatorname{Red}(\alpha)} (d_1 - a_1)(d_2 - a_2)$. Only
  Corollary~\ref{cor:w1-one} and Remark~\ref{rem:w1-one-complete} are specific
  to degenerate tori.
\end{enumerate}
\end{remark}

\subsection{Coprime weights}\label{sec:subgroups}

\begin{lemma}\label{lem:gcd}
Let $g := \gcd(w_1, w_2)$, $w_i' := w_i/g$ and
$\alpha' := \lfloor \alpha/g \rfloor$, on the same grid $Y$.
\begin{enumerate}
  \item[\textup{(i)}] The polygon $\operatorname{Red}(\alpha)$ computed with
  $(w_1, w_2, \alpha)$ coincides with the one computed with
  $(w_1', w_2', \alpha')$. Hence the code
  $C_{\alpha,Y} = \operatorname{span}\{\operatorname{ev}(x_1^{a_1}x_2^{a_2}) :
  a \in \operatorname{Red}(\alpha)\}$ does not change either.
  \item[\textup{(ii)}] The integers $\lfloor \alpha/w_1 \rfloor$ and
  $\min\{d_2 - 1, \lfloor \alpha/w_2 \rfloor\}$ do not change, and neither does
  $\min\{d_1 - 1, \lfloor (\alpha - w_2 a_2)/w_1 \rfloor\}$ for $a_2 \ge 0$.
  \item[\textup{(iii)}] If $\alpha \le w_1(d_1 - 1)$, then $\alpha' \le w_1'(d_1 - 1)$; if
  $\alpha < w_1(d_1 - 1)$, then $\alpha' < w_1'(d_1 - 1)$.
\end{enumerate}
\end{lemma}

\begin{proof}
(i) For $(a_1, a_2) \in \mathbb{Z}^2$ we have $w_1 a_1 + w_2 a_2 \le \alpha$ if
and only if $w_1' a_1 + w_2' a_2 \le \alpha/g$, and, since the left-hand side is
an integer, if and only if $w_1' a_1 + w_2' a_2 \le \alpha'$. The conditions
$0 \le a_i \le d_i - 1$ do not involve the weights, and the description of the
code follows from Remark~\ref{rem:parameters}.
(ii) We use $\lfloor \lfloor y \rfloor / n \rfloor = \lfloor y/n \rfloor$ for
real $y$ and positive integers $n$. Thus
$\lfloor \alpha/w_1 \rfloor = \lfloor (\alpha/g)/w_1' \rfloor
= \lfloor \alpha'/w_1' \rfloor$, similarly
$\lfloor \alpha/w_2 \rfloor = \lfloor \alpha'/w_2' \rfloor$, and, since
$w_2' a_2$ is an integer,
$\lfloor (\alpha - w_2 a_2)/w_1 \rfloor
= \lfloor (\alpha/g - w_2' a_2)/w_1' \rfloor
= \lfloor (\alpha' - w_2' a_2)/w_1' \rfloor$.
(iii) Put $K := w_1'(d_1 - 1)$, an integer with $w_1(d_1 - 1) = gK$. If
$\alpha \le gK$, then $\alpha' \le \alpha/g \le K$; if $\alpha < gK$, then
$\alpha' \le \alpha/g < K$.
\end{proof}

\begin{remark}\label{rem:gcd-iso}
Lemma~\ref{lem:gcd} reflects the isomorphism
$\mathbb{P}(1, w_1, w_2) \to \mathbb{P}(1, w_1', w_2')$,
$[x_0 : x_1 : x_2] \mapsto [x_0^{g} : x_1 : x_2]$, which is well defined,
since $(\gamma^g x_0^g, \gamma^{w_1} x_1, \gamma^{w_2} x_2) =
(\mu x_0^g, \mu^{w_1'} x_1, \mu^{w_2'} x_2)$ with $\mu = \gamma^g$, and which
fixes the points $[1 : x_1 : x_2]$ and pulls back the polynomials of degree
$\alpha'$ to polynomials of degree $g\alpha'$; by
Lemma~\ref{lem:gcd}(i), $C_{\alpha,Y} = C_{g\alpha',Y}$. Note, however, that
for a degenerate torus $d_1, d_2$ are computed from the original weights, so
that after the reduction the grid $G_1 \times G_2$ is in general not the
degenerate torus of $\mathbb{P}(1, w_1', w_2')$. For
instance, for $q = 13$ and $(w_1, w_2) = (4, 6)$ we have $(d_1, d_2) = (3, 2)$,
and the reduced weights $(2, 3)$ have to be used with $(d_1, d_2) = (3, 2)$,
whereas the degenerate torus of $\mathbb{P}(1, 2, 3)$ has
$(d_1, d_2) = (6, 4)$. This is one reason for working with arbitrary grids:
by Lemma~\ref{lem:gcd}, we may assume $\gcd(w_1, w_2) = 1$
whenever this is convenient.
\end{remark}

\section{Minimum Distance: Case Analysis by Degree}
\label{sec:cases}

In this section we determine the minimum distance for large degrees and, for
small degrees, in the cases in which the minimum of $L$ is attained at an
endpoint of the boundary of $\operatorname{Red}(\alpha)$. Among the results of
this section, only Proposition~\ref{prop:trivial}, Theorem~\ref{thm:large},
Proposition~\ref{prop:w1-one-general} and the reduction
\eqref{eq:dmin-1var}--\eqref{eq:L-ge-g} of Section~\ref{sec:endpoint} are used in
the proof of the Main Theorem; the other results give closed formulas in
further explicit ranges of the parameters. In the examples, a triple
$(q; w_1, w_2)$ refers to the degenerate torus $Y_Q$ of
$\mathbb{P}(1, w_1, w_2)$ over $\mathbb{F}_q$, that is,
$d_i = (q-1)/\gcd(q-1, w_i)$.

\subsection{Large degree cases}
\label{sec:large}

We begin with the regime $\alpha \ge w_1(d_1-1)$, where the minimum distance
admits a closed-form expression.

\begin{proposition}\label{prop:trivial}
If $\alpha \ge w_1(d_1 - 1) + w_2(d_2 - 1)$, then
\[
  d_{\min}(C_{\alpha,Y}) = 1 .
\]
\end{proposition}

\begin{proof}
Every point $(a_1,a_2)$ of the box satisfies
$w_1 a_1 + w_2 a_2 \le w_1(d_1-1) + w_2(d_2-1) \le \alpha$, so $\operatorname{Red}(\alpha) = \{0, \dots, d_1 - 1\} \times \{0, \dots, d_2 - 1\}$ is the whole box. In particular $(d_1 - 1, d_2 - 1) \in \operatorname{Red}(\alpha)$
and $L(d_1 - 1, d_2 - 1) = 1$.
\end{proof}

\begin{remark}
In the situation of Proposition~\ref{prop:trivial}, the dimension of the code
is $|\operatorname{Red}(\alpha)| = d_1 d_2 = |Y|$, so $C_{\alpha,Y}$ is the whole space
$\mathbb{F}_q^{\,d_1 d_2}$.
\end{remark}

The following result is~\cite[Theorem~5.3]{sahin2024codes}; we include a short
proof in terms of $\operatorname{Red}(\alpha)$ for completeness.

\begin{theorem}\label{thm:large}
Assume
\[
  w_1(d_1 - 1) \ \le\ \alpha\ <\ w_1(d_1 - 1) + w_2(d_2 - 1),
\]
and set
\[
  \beta := \Bigl\lfloor \frac{\alpha - w_1(d_1 - 1)}{w_2} \Bigr\rfloor .
\]
Then the minimum of $L$ over $\operatorname{Red}(\alpha)$ is attained at $(d_1 - 1, \beta)$, and
\[
  d_{\min}(C_{\alpha,Y}) = d_2 - \beta .
\]
\end{theorem}
 
\begin{proof}
Write $\alpha = w_1(d_1 - 1) + \beta w_2 + \rho$ with $0 \le \rho < w_2$. The
upper bound on $\alpha$ gives $\beta \le d_2 - 2$, so
$(d_1 - 1, \beta) \in \operatorname{Red}(\alpha)$, and $L(d_1 - 1, \beta) = d_2 - \beta$. It
remains to show that $L(a_1,a_2) \ge d_2 - \beta$ for every
$(a_1,a_2) \in \operatorname{Red}(\alpha)$.
 
If $a_2 \le \beta$, then $L(a_1,a_2) \ge d_2 - a_2 \ge d_2 - \beta$, since
$d_1 - a_1 \ge 1$.
 
If $a_2 = \beta + \ell$ with $\ell \ge 1$, then, using $\rho < w_2$ and
$w_1 \le w_2$,
\[
  w_1 a_1 \le \alpha - w_2 a_2 = w_1(d_1 - 1) + \rho - \ell w_2
  < w_1(d_1 - 1) - (\ell - 1) w_2 \le w_1 (d_1 - \ell),
\]
so $d_1 - a_1 \ge \ell + 1$. Setting $y := d_2 - a_2 \ge 1$, we obtain
\[
  L(a_1,a_2) \ \ge\ (\ell + 1)\, y \ \ge\ \ell + y \ =\ d_2 - \beta,
\]
where the middle inequality is $\ell(y - 1) \ge 0$.
\end{proof}

\begin{remark}
For $\alpha = w_1(d_1 - 1)$ we have $\beta = 0$, and
Theorem~\ref{thm:large} gives $d_{\min} = d_2$, in agreement with
Theorem~\ref{thm:monotone} and the other results for
$\alpha \le w_1(d_1-1)$. Together with Proposition~\ref{prop:trivial},
Theorem~\ref{thm:large} therefore determines $d_{\min}$ for every
$\alpha \ge w_1(d_1 - 1)$.
\end{remark}

\begin{example}
Let $(q; w_1, w_2) = (31; 4, 9)$, so that $d_1 = 15$, $d_2 = 10$,
$w_1(d_1 - 1) = 56$ and $w_1(d_1-1) + w_2(d_2-1) = 137$.
\begin{enumerate}
  \item For $\alpha \ge 137$, Proposition~\ref{prop:trivial} gives
  $d_{\min} = 1$.
  \item For $\alpha = 70$, we have $\beta = \lfloor 14/9 \rfloor = 1$, and
  Theorem~\ref{thm:large} gives $d_{\min} = 10 - 1 = 9$, attained at
  $(d_1 - 1, \beta) = (14, 1)$.
\end{enumerate}
\end{example}

% ---------------------------------------------------------------
\subsection{Monotonic regimes and endpoint minimizers}
\label{sec:monotonic}

We now turn to the complementary regime $\alpha \le w_1(d_1-1)$, where the minimization is more subtle. We write
\[
  M := \Bigl\lfloor \frac{w_2}{w_1} \Bigr\rfloor,
  \qquad
  A := \Bigl\lfloor \frac{\alpha}{w_1} \Bigr\rfloor,
  \qquad
  B := \min\Bigl\{ d_2 - 1,\ \Bigl\lfloor \frac{\alpha}{w_2} \Bigr\rfloor \Bigr\}.
\]
Since $w_1 \le w_2$, we have $M \ge 1$. Every $(a_1,a_2) \in \operatorname{Red}(\alpha)$
satisfies $a_1 \le A$ and $a_2 \le B$. We call a point \emph{admissible} if it belongs to
$\operatorname{Red}(\alpha)$, and we use the same word for the values of $a_1$
or $a_2$ of the admissible points on a given line.

\begin{theorem}\label{thm:monotone}
Assume $d_1 \le M d_2$ and $\alpha \le w_1(d_1-1)$.
Then the minimum of $L$ over $\operatorname{Red}(\alpha)$ is attained at $(A, 0)$, and
\[
  d_{\min}(C_{\alpha,Y}) = d_2\Bigl(d_1 - \Bigl\lfloor \frac{\alpha}{w_1} \Bigr\rfloor\Bigr).
\]
\end{theorem}

\begin{proof}
Consider an arbitrary point $(a_1,a_2) \in \operatorname{Red}(\alpha)$. Let $a_0:=a_1+Ma_2$. Consider the line $x+My=a_0$through this point with slope $-1/M$.  point $(a_1 + M a_2,\, 0)$.

\emph{Claim 1:} The x-intercept $(a_0, 0)$ belongs to $\operatorname{Red}(\alpha)$.
Since $M w_1 \le w_2$,
\[
  w_1(a_1 + M a_2) = w_1 a_1 + M w_1 a_2 \le w_1 a_1 + w_2 a_2 \le \alpha .
\]
Hence $a_1 + M a_2 \le \alpha/w_1$, and since $a_1 + M a_2$ is an integer,
$a_1 + M a_2 \le A \le d_1 - 1$, where the last inequality follows from
$\alpha \le w_1(d_1 - 1)$.

\emph{Claim 2:} For any lattice point $(a_1,a_2)$ on the line $a_1+Ma_2=a_0$ we have $L(a_1,a_2) \ge L(a_0,\, 0)$ 
A direct computation gives
\[
\begin{aligned}
  L(a_1,a_2) - L(a_1 + M a_2,\, 0)
  &= (d_1 - a_1)(d_2 - a_2) - (d_1 - a_1 - M a_2)\, d_2 \\
  &= a_2\,\bigl(M d_2 - d_1 + a_1\bigr).
\end{aligned}
\]
Since $a_2 \ge 0$, $a_1 \ge 0$ and $d_1 \le M d_2$, this difference is
non-negative.

Hence the minimum of $L$ is on the $a_1$-axis. On the $a_1$-axis,
$L(a_1, 0) = (d_1 - a_1)\, d_2$ is strictly decreasing in $a_1$, and the
largest admissible value is $a_1 = A$. Hence, by Claims 1 and 2,
\[
  L(a_1,a_2) \ge L(a_1 + M a_2,\, 0) \ge L(A, 0) = d_2 (d_1 - A)
\]
for every $(a_1,a_2) \in \operatorname{Red}(\alpha)$. Since $(A,0) \in \operatorname{Red}(\alpha)$, the
minimum of $L$ is $d_2(d_1 - A)$.
\end{proof}

\begin{example}\label{ex:monotone}
Let $q = 31$, $w_1 = 4$, $w_2 = 9$ and $\alpha = 34$. Then $d_1 = 15$,
$d_2 = 10$, $M = 2$ and $A = 8$, so $d_1 = 15 \le 20 = M d_2$. By
Theorem~\ref{thm:monotone}, $d_{\min} = 10\,(15 - 8) = 70$, attained at
$(8, 0)$. For instance, the point $(4,2)$ is moved to $(8,0)$ and
$L(4,2) = 88 \ge 70 = L(8,0)$; the point $(1,3)$ is moved to $(7,0)$ and
$L(1,3) = 98 \ge 80 = L(7,0)$. In both cases the difference equals
$a_2(M d_2 - d_1 + a_1) = 18$.
\end{example}

\begin{figure}[H]
\centering
\begin{tikzpicture}[scale=0.85]
  \draw[->] (-0.3,0) -- (9.6,0) node[right] {$a_1$};
  \draw[->] (0,-0.3) -- (0,4.4) node[above] {$a_2$};
  \foreach \x in {0,...,8} \node[below] at (\x,-0.2) {\scriptsize $\x$};
  \foreach \y in {1,...,3} \node[left] at (-0.2,\y) {\scriptsize $\y$};
  \draw[blue] (8.5,0) -- (0,3.778);
  \node[blue,right] at (0.6,3.85) {\scriptsize $4a_1 + 9a_2 = 34$};
  \foreach \x in {0,...,8} \fill (\x,0) circle (2.5pt);
  \foreach \x in {0,...,6} \fill (\x,1) circle (2.5pt);
  \foreach \x in {0,...,4} \fill (\x,2) circle (2.5pt);
  \foreach \x in {0,...,1} \fill (\x,3) circle (2.5pt);
  \draw[red][->,dashed,thick,shorten >=4pt,shorten <=4pt] (4,2) to (8,0);
  \draw[red][->,dashed,thick,shorten >=4pt,shorten <=4pt] (1,3) to (7,0);
  \draw[red][->,dashed,thick,shorten >=4pt,shorten <=4pt] (0,3) to (6,0);
  \draw[red][->,dashed,thick,shorten >=4pt,shorten <=4pt] (1,2) to (5,0);
  \draw[red][->,dashed,thick,shorten >=4pt,shorten <=4pt] (0,2) to (4,0);
  \draw[red][->,dashed,thick,shorten >=4pt,shorten <=4pt] (1,1) to (3,0);
  \draw[red][->,dashed,thick,shorten >=4pt,shorten <=4pt] (0,1) to (2,0);
  \draw[green][very thick] (8,0) circle (6pt);
  \node[above right] at (8.1,0.15) {\scriptsize $(A,0)$};
\end{tikzpicture}
\caption{The lattice points of $\operatorname{Red}(34)$ for
Example~\ref{ex:monotone} and the sliding
$(a_1,a_2) \mapsto (a_1 + M a_2, 0)$ used in the proof of
Theorem~\ref{thm:monotone}.}
\label{fig:sliding}
\end{figure}
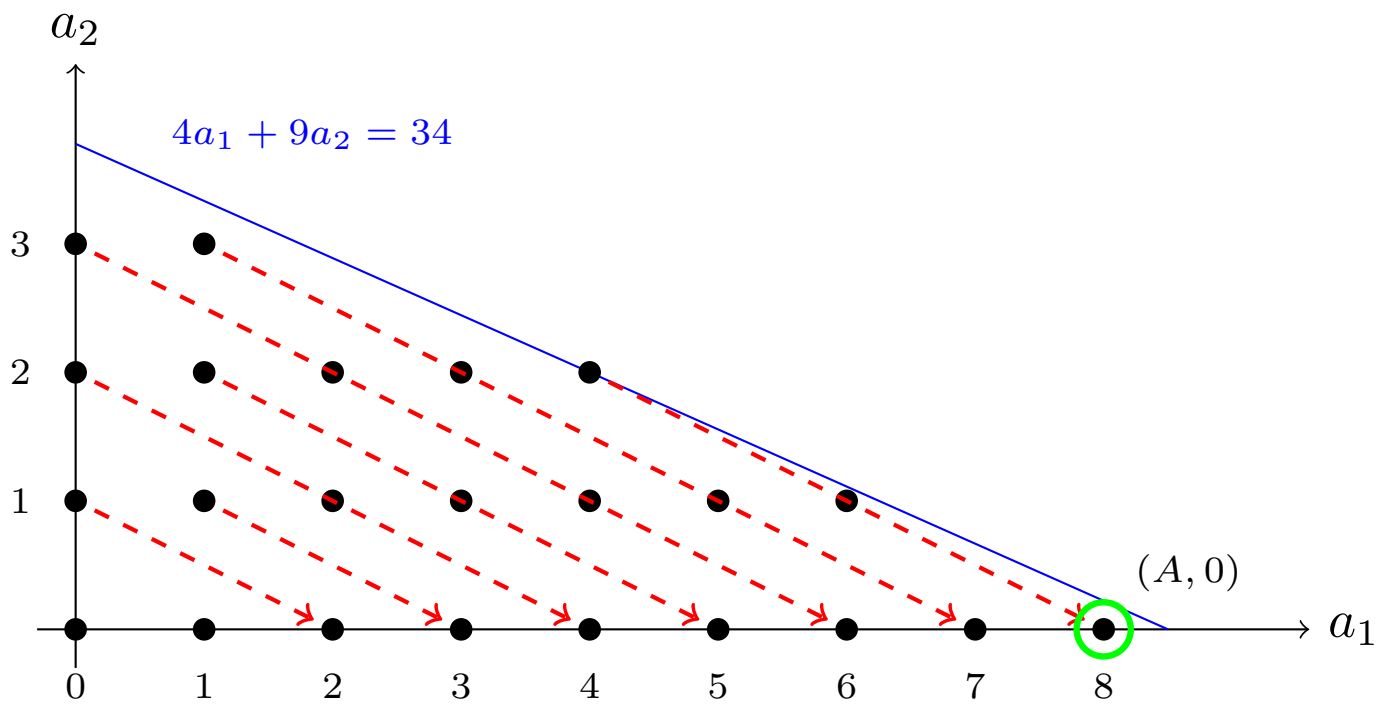

\begin{corollary}\label{cor:w1-one}
Let $Y = Y_Q$ be the degenerate torus of $\mathbb{P}(1, 1, w_2)$, and assume
$\alpha \le q - 2$. Then
\[
  d_{\min}(C_{\alpha,Y_Q}) = d_2\,(q - 1 - \alpha),
\]
attained at $(\alpha, 0)$.
\end{corollary}
 
\begin{proof}
Since $w_1 = 1$, we have $d_1 = q - 1$, $M = w_2$ and $A = \alpha$, and the
assumption $\alpha \le q - 2$ reads $\alpha \le w_1(d_1 - 1)$. Since
$d_2 = (q-1)/\gcd(q - 1, w_2)$ and $\gcd(q - 1, w_2) \le w_2$,
\[
  M d_2 = w_2 \cdot \frac{q - 1}{\gcd(q - 1, w_2)} \ \ge\ q - 1 = d_1 .
\]
Hence the hypotheses of Theorem~\ref{thm:monotone} hold, and it gives
$d_{\min} = d_2 (d_1 - A) = d_2 (q - 1 - \alpha)$.
\end{proof}
 
\begin{remark}\label{rem:w1-one-complete}
Together with Proposition~\ref{prop:trivial} and Theorem~\ref{thm:large},
Corollary~\ref{cor:w1-one} determines the minimum distance for every degree
for the degenerate torus of the weighted projective plane $\mathbb{P}(1,1,w_2)$:
\[
  d_{\min}(C_{\alpha,Y_Q}) =
  \begin{cases}
    d_2\,(q - 1 - \alpha)
      & \text{if } \alpha \le q - 2, \\[4pt]
    d_2 - \Bigl\lfloor \dfrac{\alpha - (q - 2)}{w_2} \Bigr\rfloor
      & \text{if } q - 2 \le \alpha < q - 2 + w_2(d_2 - 1), \\[10pt]
    1 & \text{if } \alpha \ge q - 2 + w_2(d_2 - 1).
  \end{cases}
\]
This is \cite[Theorem~5.1]{sahin2024codes}.
\end{remark}

Corollary~\ref{cor:w1-one} uses $d_1 = q - 1$ and
$d_2 = (q-1)/\gcd(q-1, w_2)$. For an arbitrary grid the case $w_1 = 1$ is
settled by the following proposition.

\begin{proposition}\label{prop:w1-one-general}
Assume $w_1 = 1$ and $\alpha \le d_1 - 1$. Then
\[
  d_{\min}(C_{\alpha,Y})
  = \min\bigl\{\, d_2 (d_1 - \alpha),\ (d_2 - B)(d_1 - \alpha + w_2 B) \,\bigr\}.
\]
More precisely, the minimum is attained at $(\alpha, 0)$ if
$w_2(d_2 - B) \ge d_1 - \alpha$, and at $(\alpha - w_2 B, B)$ if
$w_2(d_2 - B) \le d_1 - \alpha$.
\end{proposition}

\begin{proof}
Since $w_1 = 1$ and $\alpha \le d_1 - 1$, for $0 \le a_2 \le B$ the largest $a_1$
with $(a_1, a_2) \in \operatorname{Red}(\alpha)$ is $\alpha - w_2 a_2$. As
$L(a_1, a_2)$ is strictly decreasing in $a_1$, the minimum of $L$ over
$\operatorname{Red}(\alpha)$ is the minimum over the integers
$0 \le a_2 \le B$ of
\[
  f(a_2) := (d_1 - \alpha + w_2 a_2)(d_2 - a_2),
\]
a strictly concave quadratic polynomial in $a_2$ (with leading coefficient
$-w_2 < 0$). Hence the minimum is attained at $a_2 = 0$ or $a_2 = B$, and the
comparison follows from
$f(B) - f(0) = B\bigl(w_2(d_2 - B) - (d_1 - \alpha)\bigr)$.
\end{proof}

\begin{remark}\label{rem:w1-one-general}
\begin{enumerate}
  \item For the degenerate torus of $\mathbb{P}(1, 1, w_2)$ we have
  $w_2 d_2 \ge q - 1 = d_1$ (see the proof of
  Corollary~\ref{cor:w1-one}) and $w_2 B \le \alpha$, so
  $w_2(d_2 - B) - (d_1 - \alpha) = (w_2 d_2 - d_1) + (\alpha - w_2 B) \ge 0$,
  and Proposition~\ref{prop:w1-one-general} gives
  Corollary~\ref{cor:w1-one}.
  \item Corollary~\ref{cor:w1-one} cannot be applied after the reduction of
  Lemma~\ref{lem:gcd}. For the degenerate torus with
  $(q; w_1, w_2; \alpha) = (13; 2, 4; 5)$ we have
  $d_1 = 6$, $d_2 = 3$, and the reduced data are $(w_1, w_2, \alpha) =
  (1, 2, 2)$ on the same grid; Corollary~\ref{cor:w1-one} would give
  $d_2(q - 1 - 2) = 30$, whereas Proposition~\ref{prop:w1-one-general} gives
  the correct value $d_{\min} = 3 \cdot (6 - 2) = 12$.
  \item If Proposition~\ref{prop:w1-one-general} is applied to the
  degenerate torus after the reduction of Lemma~\ref{lem:gcd}, that is,
  originally $w_1 \mid w_2$, then
  $\gcd(q - 1, w_2) \le \gcd(q - 1, w_1) \cdot (w_2/w_1)$ gives
  $(w_2/w_1)\, d_2 \ge d_1$, so Theorem~\ref{thm:monotone} already applies and
  the minimum is attained at $(A, 0)$. The second endpoint occurs for other
  grids: for $q = 13$,
  $A_1 = \mathbb{F}_{13}^*$, $A_2 = \{\pm 1\}$ (so $d_1 = 12$, $d_2 = 2$),
  $(w_1, w_2) = (1, 2)$ and $\alpha = 5$, we have $B = 1$,
  $f(0) = 14 > 9 = f(1)$, so $d_{\min} = 9$, attained at $(3, 1)$.
\end{enumerate}
\end{remark}
\begin{theorem}\label{thm:upward}
Assume $\alpha \le w_1(d_1-1)$ and
\[
  d_1 - \Bigl\lfloor \frac{\alpha}{w_1} \Bigr\rfloor \ \ge\ (M+1)(d_2 - B).
\]
Then the minimum of $L$ over $\operatorname{Red}(\alpha)$ is attained on the row
$a_2 = B$, and
\[
  d_{\min}(C_{\alpha,Y}) = (d_2 - B)\Bigl(d_1 - \Bigl\lfloor \frac{\alpha - w_2 B}{w_1} \Bigr\rfloor\Bigr).
\]
\end{theorem}

\begin{proof}
Let $(a_1,a_2) \in \operatorname{Red}(\alpha)$. We move this point to the top row
$a_2 = B$, lowering $a_1$ by $M+1$ for each row we go up. More precisely, we
consider the point $(a_1', B)$, where
\[
  a_1' := \max\bigl\{0,\ a_1 - (M+1)(B - a_2)\bigr\}.
\]
Since every admissible point satisfies $a_1 \le A$, the hypothesis gives
\begin{equation}\label{eq:upward-key}
  d_1 - a_1 \ \ge\ d_1 - A \ \ge\ (M+1)(d_2 - B).
\end{equation}

\emph{Claim 1:} The point $(a_1', B)$ belongs to $\operatorname{Red}(\alpha)$.

Clearly $0 \le a_1' \le a_1 \le d_1 - 1$ and $B \le d_2 - 1$. If $a_1' = 0$,
then $w_1 a_1' + w_2 B = w_2 B \le \alpha$ by the definition of $B$. Otherwise
$a_1' = a_1 - (M+1)(B - a_2)$, and since $(M+1) w_1 > w_2$,
\[
  w_1 a_1' + w_2 B
  = w_1 a_1 + w_2 a_2 - (B - a_2)\bigl((M+1) w_1 - w_2\bigr)
  \le w_1 a_1 + w_2 a_2 \le \alpha .
\]

\emph{Claim 2:} $L(a_1,a_2) \ge L(a_1', B)$.

If $a_1 \ge (M+1)(B - a_2)$, then $a_1' = a_1 - (M+1)(B - a_2)$, and a direct
computation gives
\[
  L(a_1,a_2) - L(a_1', B)
  = (B - a_2)\bigl[(d_1 - a_1) - (M+1)(d_2 - B)\bigr] \ \ge\ 0
\]
by \eqref{eq:upward-key}. If $a_1 < (M+1)(B - a_2)$, then $a_1' = 0$ and
\[
\begin{aligned}
  L(a_1,a_2) - L(0, B)
  &= (B - a_2)(d_1 - a_1) - a_1 (d_2 - B) \\
  &\ge (B - a_2)(M+1)(d_2 - B) - a_1 (d_2 - B)
     && \text{by \eqref{eq:upward-key}} \\
  &= (d_2 - B)\bigl[(M+1)(B - a_2) - a_1\bigr] \ >\ 0 .
\end{aligned}
\]

\emph{Claim 3:} the minimum on the line $a_2 = B$.

$L(a_1, B) = (d_1 - a_1)(d_2 - B)$ is strictly
decreasing in $a_1$, and the largest admissible value is
$\lfloor (\alpha - w_2 B)/w_1 \rfloor \le A \le d_1 - 1$.

By Claims 1 and 2, every value of $L$ on $\operatorname{Red}(\alpha)$ is at least a value
of $L$ on the top row, and by Claim 3 the smallest of these is
$(d_2 - B)\bigl(d_1 - \lfloor (\alpha - w_2 B)/w_1 \rfloor\bigr)$.
\end{proof}

\begin{example}\label{ex:upward}
Let $(q; w_1, w_2; \alpha) = (11; 3, 4; 12)$. Then $d_1 = 10$, $d_2 = 5$,
$M = 1$, $A = 4$ and $B = \min\{4, 3\} = 3$. Here $d_1 = 10 > 5 = M d_2$, so
Theorem~\ref{thm:monotone} does not apply, but
$d_1 - A = 6 \ge 4 = (M+1)(d_2 - B)$. By Theorem~\ref{thm:upward},
$d_{\min} = (5 - 3)\,(10 - 0) = 20$, attained at $(0, 3)$.
\end{example}

\begin{remark}\label{rem:gap}
Assume $\alpha \le w_1(d_1-1)$. Theorems~\ref{thm:monotone} and
\ref{thm:upward} determine $d_{\min}$ whenever $d_1 \le M d_2$ or
$d_1 - A \ge (M+1)(d_2 - B)$. The remaining cases are those with
\[
  M d_2 \ <\ d_1 \ <\ A + (M+1)(d_2 - B).
\]
In the remaining cases, Theorem~\ref{thm:endpoint} and
Corollary~\ref{thm:endpoints-on-line} often still apply; otherwise the minimum may be
attained at an interior point, and we use the method of
Section~\ref{sec:jumping}.
\end{remark}

\begin{remark}
The two sliding arguments use steps of length $M$ (downwards) and $M + 1$
(upwards). These are exactly the two possible lengths of the steps of the
staircase studied in Section~\ref{sec:jumping}.
\end{remark}

\subsection{An endpoint criterion}\label{sec:endpoint}
For fixed $a_2$,
the function $L(a_1,a_2) = (d_1 - a_1)(d_2 - a_2)$ is strictly decreasing in
$a_1$, so its minimum on each horizontal line of $\operatorname{Red}(\alpha)$ is attained at
the largest admissible value of $a_1$, namely
\[
  N_{a_2} := \min\Bigl\{ d_1 - 1,\ \Bigl\lfloor \frac{\alpha - w_2 a_2}{w_1}
  \Bigr\rfloor \Bigr\}, \qquad 0 \le a_2 \le B.
\]
The minimization of $L$ over $\operatorname{Red}(\alpha)$ therefore reduces to the one-variable
function
\[
  \widetilde{L}(a_2) := L(N_{a_2}, a_2) = (d_1 - N_{a_2})(d_2 - a_2),
  \qquad 0 \le a_2 \le B,
\]
and, by Proposition~\ref{prop:reduction},
\begin{equation}\label{eq:dmin-1var}
  d_{\min}(C_{\alpha,Y})
  = \min_{(a_1,a_2) \in \operatorname{Red}(\alpha)} L(a_1,a_2)
  = \min_{0 \le a_2 \le B} \widetilde{L}(a_2).
\end{equation}
This reduction to $\widetilde{L}$ follows the footprint approach
of \cite{cakiroglu2025codes}, adapted here to grids. Equation~\eqref{eq:dmin-1var} also follows
from~\cite[Theorem~3.9(iii)]{camps2020polar}, since the maximal elements of
$\operatorname{Red}(\alpha)$ with respect to the componentwise order are among
the points $(N_{a_2}, a_2)$.

When $\alpha \le w_1(d_1-1)$, we have
$\lfloor (\alpha - w_2 a_2)/w_1 \rfloor \le A \le d_1 - 1$ for all $a_2 \ge 0$,
so the cap $d_1 - 1$ is never active and
\begin{equation}\label{eq:N-floor}
  N_{a_2} = \Bigl\lfloor \frac{\alpha - w_2 a_2}{w_1} \Bigr\rfloor
  \qquad (0 \le a_2 \le B).
\end{equation}
Let $g(a_2) = \bigl(d_1 - \frac{\alpha - w_2 a_2}{w_1}\bigr)(d_2 - a_2)$ be
the continuous counterpart of $\widetilde{L}$.
\begin{equation}\label{eq:L-ge-g}
  \widetilde{L}(a_2) \ge g(a_2),
  \qquad\text{with equality if and only if } w_1 \mid \alpha - w_2 a_2.
\end{equation}
Since $g$ is strictly concave, its minimum over any compact interval is
attained at one of the endpoints. The idea is to compare the endpoints with a lower bound for the interior values.
This continuous relaxation is also the starting point
of~\cite[Proposition~9]{geil2013weighted}, whose bounds for the minimum
distance are exact under integrality conditions; Theorem~\ref{thm:endpoint} and
Corollaries~\ref{thm:endpoints-on-line} and~\ref{cor:both-endpoints}
below are of the same nature, whereas Theorems~\ref{thm:large}
and~\ref{thm:monotone} give exact values without integrality conditions.

\begin{theorem}\label{thm:endpoint}
Assume $\alpha \le w_1(d_1-1)$ and $B \ge 2$. If
\begin{equation}\label{eq:endpoint}
  \min\{\widetilde{L}(0),\, \widetilde{L}(B)\} \;\le\; \min\{g(1),\, g(B-1)\},
\end{equation}
then
\[
\begin{aligned}
  d_{\min}(C_{\alpha,Y}) &= \min\{\widetilde{L}(0),\, \widetilde{L}(B)\} \\
  &= \min\Bigl\{ d_2\Bigl(d_1 - \Bigl\lfloor \frac{\alpha}{w_1} \Bigr\rfloor\Bigr),\
     (d_2 - B)\Bigl(d_1 - \Bigl\lfloor \frac{\alpha - w_2 B}{w_1} \Bigr\rfloor\Bigr) \Bigr\}.
\end{aligned}
\]
\end{theorem}

\begin{proof}
By \eqref{eq:dmin-1var},
$d_{\min}(C_{\alpha,Y}) = \min_{0 \le a_2 \le B} \widetilde{L}(a_2)$.
We partition the domain into boundary indices $\{0, B\}$ and interior indices
$\{1, \dots, B-1\}$.

For any interior point $a_2 \in \{1, \dots, B-1\}$, applying
\eqref{eq:L-ge-g} and the concavity of $g$ yields
\[
  \widetilde{L}(a_2) \;\ge\; g(a_2) \;\ge\; \min\{g(1),\, g(B-1)\}.
\]
Under condition \eqref{eq:endpoint},
\[
  \widetilde{L}(a_2) \;\ge\; \min\{\widetilde{L}(0),\, \widetilde{L}(B)\}
  \quad \text{for all } a_2 \in \{1, \dots, B-1\}.
\]
Hence the global minimum is attained at the boundary:
\[
  d_{\min}(C_{\alpha,Y}) = \min\{\widetilde{L}(0),\, \widetilde{L}(B)\}.
\]
Substituting
$\widetilde{L}(0) = d_2\bigl(d_1 - \lfloor \tfrac{\alpha}{w_1} \rfloor\bigr)$
and
$\widetilde{L}(B) = (d_2 - B)\bigl(d_1 - \lfloor \tfrac{\alpha - w_2 B}{w_1} \rfloor\bigr)$
completes the proof.
\end{proof}

Observe that
\[
  g(1) = \Bigl(d_1 - \frac{\alpha - w_2}{w_1}\Bigr)(d_2 - 1),
  \qquad
  g(B-1) = \Bigl(d_1 - \frac{\alpha - w_2(B-1)}{w_1}\Bigr)(d_2 - B + 1).
\]
A direct computation gives
\begin{equation}\label{eq:gB-g0}
  g(B) - g(0) = \frac{B}{w_1}\Bigl(w_2(d_2 - B) - (w_1 d_1 - \alpha)\Bigr).
\end{equation}
Hence $w_2(d_2 - B) \ge w_1 d_1 - \alpha$ implies $g(0) \le g(B)$, and
$w_2(d_2 - B) \le w_1 d_1 - \alpha$ implies $g(B) \le g(0)$. For $B \ge 1$ these
implications are equivalences; for $B = 0$ we have $g(0) = g(B)$ trivially.

\begin{corollary}\label{thm:endpoints-on-line}
Assume $\alpha \le w_1(d_1-1)$.
\begin{enumerate}
  \item[\textup{(i)}] If $w_2(d_2 - B) \ge (w_1 d_1 - \alpha)$ and
  $w_1 \mid \alpha$, then
  \[
    d_{\min}(C_{\alpha,Y}) = d_2\Bigl(d_1 - \frac{\alpha}{w_1}\Bigr).
  \]
  \item[\textup{(ii)}] If $w_2(d_2 - B) \le (w_1 d_1 - \alpha)$ and
  $w_1 \mid (\alpha - w_2 B)$, then
  \[
    d_{\min}(C_{\alpha,Y}) = (d_2 - B)\Bigl(d_1 - \frac{\alpha - w_2 B}{w_1}\Bigr).
  \]
\end{enumerate}
\end{corollary}

\begin{proof}
We verify condition~\eqref{eq:endpoint} of Theorem~\ref{thm:endpoint},
using the equality condition in \eqref{eq:L-ge-g}:
\begin{enumerate}
  \item[(i)] Since $w_1 \mid \alpha$, we have $\widetilde L(0) = g(0)$, and since
  $w_2(d_2 - B) \ge w_1 d_1 - \alpha$ we have $g(0) \le g(B)$. Furthermore,
  since $\widetilde L(B) \ge g(B)$,
  \[
    \widetilde L(0) = g(0) \le g(B) \le \widetilde L(B).
  \]
  If $B \le 1$, the only admissible values are $a_2 = 0$ and $a_2 = B$, so the
  minimum is $\widetilde L(0)$. If $B \ge 2$, then, since the minimum of $g$ on
  $[0,B]$ is attained at an endpoint,
  $g(1) \ge \min\{g(0), g(B)\} = g(0)$ and similarly $g(B-1) \ge g(0)$. Hence
  $\min\{g(1), g(B-1)\} \ge g(0) = \widetilde L(0)$, so condition
  \eqref{eq:endpoint} holds and the minimum is attained at $a_2 = 0$:
  \[
    d_{\min}(C_{\alpha,Y}) = \widetilde L(0) = d_2\Bigl(d_1 - \frac{\alpha}{w_1}\Bigr).
  \]

  \item[(ii)] Similarly, since $w_1 \mid (\alpha - w_2 B)$, we have
  $\widetilde L(B) = g(B)$, and the condition $w_2(d_2 - B) \le w_1 d_1 - \alpha$
  implies $g(B) \le g(0)$, so
  $\widetilde L(B) = g(B) \le g(0) \le \widetilde L(0)$.
  If $B \le 1$, the minimum is $\widetilde L(B)$. If $B \ge 2$, then
  $g(1) \ge \min\{g(0), g(B)\} = g(B)$ and similarly $g(B-1) \ge g(B)$, so
  $\min\{g(1), g(B-1)\} \ge g(B) = \widetilde L(B)$. Hence condition
  \eqref{eq:endpoint} holds and the minimum is attained at $a_2 = B$:
  \[
    d_{\min}(C_{\alpha,Y}) = \widetilde L(B) = (d_2 - B)\Bigl(d_1 - \frac{\alpha - w_2 B}{w_1}\Bigr).
  \]
\end{enumerate}
\end{proof}

\begin{corollary}\label{cor:both-endpoints}
Assume $\alpha \le w_1(d_1-1)$. If $w_1 \mid \alpha$ and $w_1 \mid B$, then
\[
  d_{\min}(C_{\alpha,Y})
  = \min\Bigl\{ d_2\Bigl(d_1 - \frac{\alpha}{w_1}\Bigr),\
     (d_2 - B)\Bigl(d_1 - \frac{\alpha - w_2 B}{w_1}\Bigr) \Bigr\}.
\]
\end{corollary}

\begin{proof}
Since $w_1 \mid \alpha$ and $w_1 \mid B$, also $w_1 \mid \alpha - w_2 B$, so
$\widetilde L(0) = g(0)$ and $\widetilde L(B) = g(B)$ by \eqref{eq:L-ge-g}. If
$w_2(d_2 - B) \ge w_1 d_1 - \alpha$, then
Corollary~\ref{thm:endpoints-on-line}(i) gives
$d_{\min}(C_{\alpha,Y}) = \widetilde L(0)$, and $\widetilde L(0) = g(0) \le g(B)
= \widetilde L(B)$ by \eqref{eq:gB-g0}. Otherwise
Corollary~\ref{thm:endpoints-on-line}(ii) gives
$d_{\min}(C_{\alpha,Y}) = \widetilde L(B) \le \widetilde L(0)$. In both cases
$d_{\min}(C_{\alpha,Y}) = \min\{\widetilde L(0), \widetilde L(B)\}$, which is the
stated formula.
\end{proof}

\section{Jumping Points}\label{sec:jumping}

The results of Section~\ref{sec:cases} determine $d_{\min}$ by closed
formulas in many cases. In the remaining cases (see Remark~\ref{rem:gap}) the
minimum of $\widetilde L$ may be attained at an interior point. In this section we
show that, even then, it suffices to evaluate $\widetilde L$ at a small, explicitly
described set of candidates.

Throughout this section we assume $\alpha \le w_1(d_1 - 1)$,
$\gcd(w_1,w_2) = 1$ and $w_1 \ge 2$. By Lemma~\ref{lem:gcd} and
Remark~\ref{rem:gcd-iso} the assumption $\gcd(w_1, w_2) = 1$ is no restriction, and the case $w_1 = 1$ is settled by
Proposition~\ref{prop:w1-one-general}. By \eqref{eq:N-floor}, for $0 \le a_2 \le B$,
\[
  N_{a_2} = \Bigl\lfloor \frac{\alpha - w_2 a_2}{w_1} \Bigr\rfloor .
\]
We call the points
\[
  P_{a_2} := (N_{a_2},\, a_2), \qquad 0 \le a_2 \le B,
\]
the \emph{boundary points} of $\operatorname{Red}(\alpha)$: $P_{a_2}$ is the right-most point of
$\operatorname{Red}(\alpha)$ on the row $a_2$, and $\widetilde L(a_2) = L(P_{a_2})$. For
$1 \le a_2 \le B$ we call
\[
  \delta_{a_2} := N_{a_2 - 1} - N_{a_2}
\]
the \emph{step} at $a_2$.

\begin{lemma}\label{lem:steps}
For every $1 \le a_2 \le B$, the step $\delta_{a_2}$ is equal to
$\lfloor w_2/w_1 \rfloor$ or $\lfloor w_2/w_1 \rfloor + 1$.
\end{lemma}

\begin{proof}
Put $x := (\alpha - w_2 a_2)/w_1$. Then $N_{a_2} = \lfloor x \rfloor$ and
$N_{a_2 - 1} = \lfloor x + w_2/w_1 \rfloor$. Since $w_2/w_1$ is not an integer
(as $\gcd(w_1, w_2) = 1$ and $w_1 \ge 2$),
$\lfloor x + w_2/w_1 \rfloor - \lfloor x \rfloor \in
\{\lfloor w_2/w_1 \rfloor,\ \lfloor w_2/w_1 \rfloor + 1\}$.
\end{proof}

As $a_2$ increases, $N_{a_2}$ decreases by $M = \lfloor w_2/w_1 \rfloor$ or by
$M + 1$ at each step. The analysis of jumping points consists of identifying
the steps equal to $M + 1$ and organizing them into families corresponding to
parallel discrete lines in the lattice (if the steps equal to $M + 1$ are in
the majority, it is more efficient to consider the steps equal to $M$; see
Remark~\ref{rem:natural-slope}).
\begin{definition}\label{def:jump}
An integer $j \in \{1, \dots, B\}$ is called a \emph{jumping point} if
\[
  \delta_j = N_{j-1} - N_j = M + 1 .
\]
The integer $j - 1$ is called the \emph{predecessor} of $j$. We denote by
$\operatorname{Jump}$ the set of jumping points.
\end{definition}
Now decompose $w_2$ and $\alpha$ as follows:
\[
  w_2 = M w_1 + k_2, \quad 0 < k_2 < w_1,
  \qquad\text{and}\qquad
  \alpha = A w_1 + r, \quad 0 \le r < w_1 .
\]
Here $k_2 \ne 0$ because $\gcd(w_1, w_2) = 1$ and $w_1 \ge 2$. The next lemma
gives an equivalent definition of a jumping point.

\begin{lemma}\label{lem:jump-mod}
An integer $j \in \{1, \dots, B\}$ is a jumping point if and only if
\[
  (\alpha - k_2 j) \bmod w_1 \ \ge\ w_1 - k_2,
\]
or equivalently, if and only if
\[
  k_2\, j \equiv r + t \pmod{w_1} \qquad\text{for some } t \in \{1, \dots, k_2\}.
\]
\end{lemma}

\begin{proof}
Substituting $w_2 = M w_1 + k_2$, we get
\[
  \alpha - w_2 j = (\alpha - k_2 j) - M j\, w_1,
  \qquad
  \alpha - w_2 (j-1) = (\alpha - k_2 j + k_2) - M (j-1)\, w_1 .
\]
Since $\lfloor y - n \rfloor = \lfloor y \rfloor - n$ for every integer $n$,
\[
  N_j = \Bigl\lfloor \frac{\alpha - k_2 j}{w_1} \Bigr\rfloor - M j,
  \qquad
  N_{j-1} = \Bigl\lfloor \frac{(\alpha - k_2 j) + k_2}{w_1} \Bigr\rfloor - M j + M .
\]
Hence
\[
  N_{j-1} - N_j = M + \Bigl\lfloor \frac{(\alpha - k_2 j) + k_2}{w_1} \Bigr\rfloor
                  - \Bigl\lfloor \frac{\alpha - k_2 j}{w_1} \Bigr\rfloor ,
\]
where, since $0 < k_2 < w_1$, the difference of the two floors equals $1$ if
$(\alpha - k_2 j) \bmod w_1 \ge w_1 - k_2$, and $0$ otherwise. This proves the
first characterization.

Now let $R := (\alpha - k_2 j) \bmod w_1$. Then $R \ge w_1 - k_2$ if and only
if $R = w_1 - t$ for some $t \in \{1, \dots, k_2\}$, that is,
$\alpha - k_2 j \equiv -t \pmod{w_1}$. Since $\alpha \equiv r \pmod{w_1}$,
this is equivalent to $k_2 j \equiv r + t \pmod{w_1}$.
\end{proof}

Since $\gcd(w_1, w_2) = 1$ and $w_2 = M w_1 + k_2$, every common divisor of
$k_2$ and $w_1$ divides $w_2$, hence $\gcd(k_2, w_1) = 1$. By B\'ezout's
identity there exist $u, v \in \mathbb{Z}$ with $k_2 u + w_1 v = 1$, so $k_2$ is
invertible modulo $w_1$; we write $k_2^{-1}$ for its inverse.

\begin{lemma}\label{lem:classes}
 For each
$t \in \{1, \dots, k_2\}$, let $c_t \in \{1, \dots, w_1\}$ be the unique
integer with
\[
  c_t \equiv k_2^{-1}(r + t) \pmod{w_1}.
\]
Then $c_1, \dots, c_{k_2}$ are pairwise distinct, and
\[
  \operatorname{Jump} = \bigl\{\, j \in \{1, \dots, B\} \ :\ j \equiv c_t \pmod{w_1}
  \text{ for some } t \in \{1, \dots, k_2\} \,\bigr\}.
\]
In particular, the jumping points form $k_2$ arithmetic progressions with
common difference (period) $w_1$.
\end{lemma}

\begin{proof}
Since $k_2$ is invertible modulo $w_1$, for fixed $t$ the congruence
$k_2 j \equiv r + t \pmod{w_1}$ is equivalent to $j \equiv c_t \pmod{w_1}$. The classes $c_t$ are
distinct because the numbers $r + t$, $t = 1, \dots, k_2$, are distinct modulo
$w_1$ (as $k_2 < w_1$). The description of $\operatorname{Jump}$ now follows from
Lemma~\ref{lem:jump-mod}.
\end{proof}

\begin{proposition}\label{prop:count}
For each $t \in \{1, \dots, k_2\}$, let $c_t$ be as in
Lemma~\ref{lem:classes}. Then the total number of jumping points is
\[
  \#\operatorname{Jump} = \sum_{t=1}^{k_2}
  \max\Bigl\{ 0,\ \Bigl\lfloor \frac{B - c_t}{w_1} \Bigr\rfloor + 1 \Bigr\}.
\]
\end{proposition}

\begin{proof}
By Lemma~\ref{lem:classes}, the jumping points in the class of $c_t$ are the
integers $c_t + m w_1$ with $m \ge 0$ and $c_t + m w_1 \le B$. If $c_t > B$,
there is no such integer, and we take $0$ in the formula. Otherwise $m$ ranges
over $\{0, 1, \dots, \lfloor (B - c_t)/w_1 \rfloor\}$, which gives
$\lfloor (B - c_t)/w_1 \rfloor + 1$ jumping points. Summing over $t$ proves the
proposition.
\end{proof}

\begin{corollary}\label{cor:count}
Every set of $w_1$ consecutive integers in $\{1, \dots, B\}$ contains exactly
$k_2$ jumping points. Consequently,
\[
  \#\operatorname{Jump} \le k_2 \Bigl\lceil \frac{B}{w_1} \Bigr\rceil .
\]
In particular, if $B < w_1$, then there are at most $k_2$ jumping points.
\end{corollary}

\begin{proof}
A set of $w_1$ consecutive integers contains exactly one representative of
each residue class modulo $w_1$, hence exactly one element of each of the
$k_2$ classes $c_1, \dots, c_{k_2}$ of Lemma~\ref{lem:classes}. The set
$\{1, \dots, B\}$ is covered by $\lceil B/w_1 \rceil$ such blocks (the last one
possibly truncated), which gives the bound.
\end{proof}

% ------------------------------------------------------------------
\subsection{The critical points}

Let $1 \le j_1 < j_2 < \dots < j_p \le B$ be the jumping points, and put
$j_{p+1} := B + 1$. Define the sets $J_0, J_1, \dots, J_p$ as follows:
\[
\begin{aligned}
  J_0 &:= \{\, P_{a_2} : 0 \le a_2 \le j_1 - 1 \,\}, \\
  J_h &:= \{\, P_{a_2} : j_h \le a_2 \le j_{h+1} - 1 \,\}
         \ \cup\ \bigl\{ (N_{j_h - 1} - 1,\ j_h - 1) \bigr\},
         \qquad 1 \le h \le p .
\end{aligned}
\]
On each $J_h$ consecutive points differ by $(-M, 1)$: inside the range
$j_h \le a_2 \le j_{h+1} - 1$ every step equals $M$, and since $j_h$ is a
jumping point,
\[
  N_{j_h} + M = N_{j_h - 1} - 1 .
\]
Hence each $J_h$ lies on a discrete line segment of slope $M$. The extra point
$(N_{j_h - 1} - 1,\, j_h - 1)$ of $J_h$, which we call the \emph{adjusted
predecessor}, lies one unit to the left of the boundary point
$P_{j_h - 1}$.

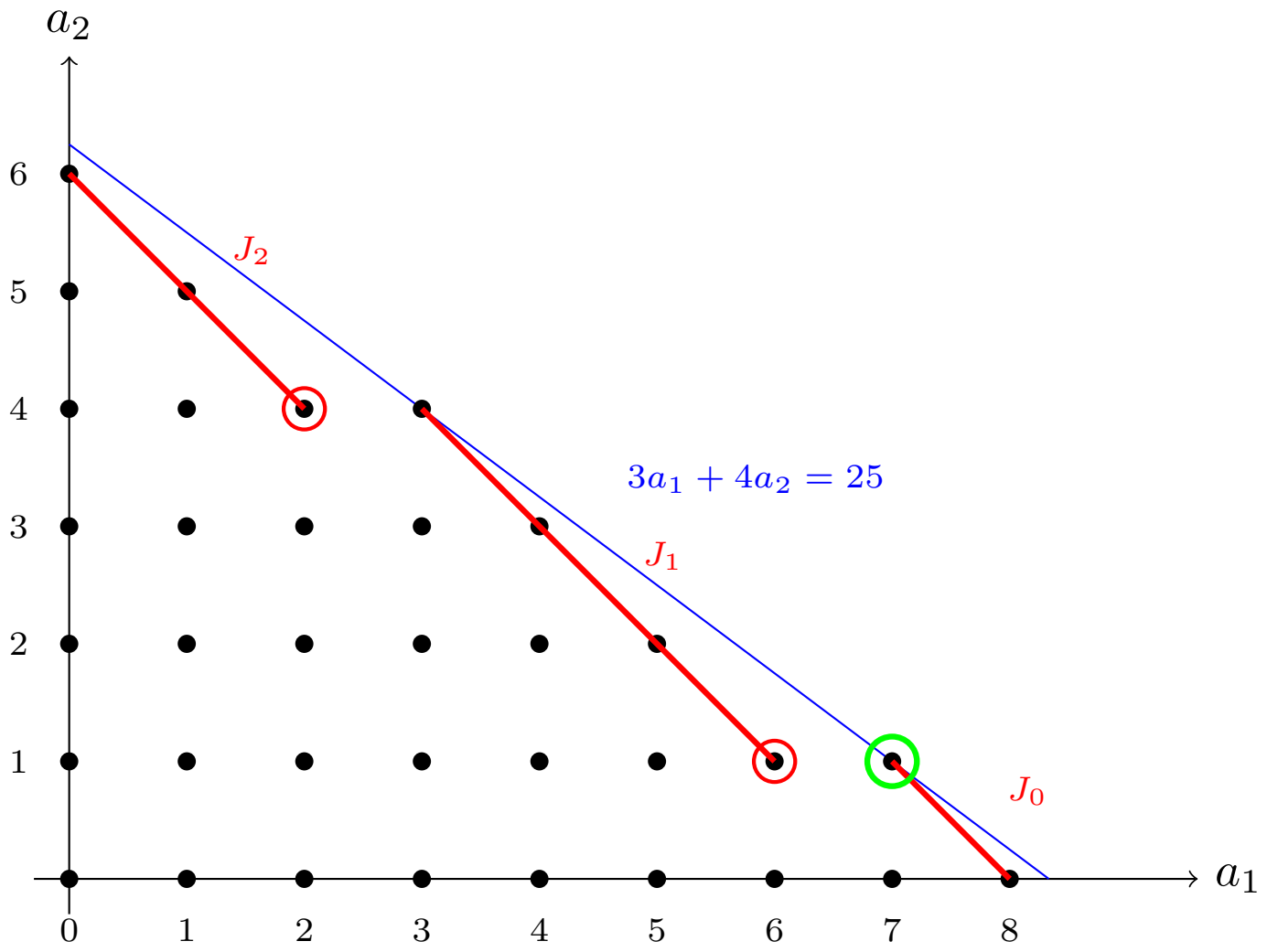
\begin{figure}[H]
\centering
\begin{tikzpicture}[scale=0.85]
  \draw[->] (-0.3,0) -- (9.6,0) node[right] {$a_1$};
  \draw[->] (0,-0.3) -- (0,7.0) node[above] {$a_2$};
  \foreach \x in {0,...,8} \node[below] at (\x,-0.2) {\scriptsize $\x$};
  \foreach \y in {1,...,6} \node[left] at (-0.2,\y) {\scriptsize $\y$};
  \draw[blue] (8.333,0) -- (0,6.25);
  \node[blue,right] at (4.6,3.4) {\scriptsize $3a_1 + 4a_2 = 25$};
  \foreach \x in {0,...,8} \fill (\x,0) circle (2.2pt);
  \foreach \x in {0,...,7} \fill (\x,1) circle (2.2pt);
  \foreach \x in {0,...,5} \fill (\x,2) circle (2.2pt);
  \foreach \x in {0,...,4} \fill (\x,3) circle (2.2pt);
  \foreach \x in {0,...,3} \fill (\x,4) circle (2.2pt);
  \foreach \x in {0,...,1} \fill (\x,5) circle (2.2pt);
  \fill (0,6) circle (2.2pt);
  \draw[red, very thick] (8,0) -- (7,1);
  \draw[red, very thick] (6,1) -- (3,4);
  \draw[red, very thick] (2,4) -- (0,6);
  \draw[red, thick] (6,1) circle (5pt);
  \draw[red, thick] (2,4) circle (5pt);
  \node[red] at (8.15,0.75) {\scriptsize $J_0$};
  \node[red] at (5.05,2.75) {\scriptsize $J_1$};
  \node[red] at (1.55,5.35) {\scriptsize $J_2$};
  \draw[green][very thick] (7,1) circle (6pt);
\end{tikzpicture}
\caption{The lattice points of $\operatorname{Red}(25)$ for
$(q; w_1, w_2; \alpha) = (97; 3, 4; 25)$, the first row of
Table~\ref{tab:jumping}. The jumping points are $2$ and $5$, and the segments
$J_0, J_1, J_2$ (red) consist of points differing by $(-M, 1) = (-1, 1)$. The
open circles are the adjusted predecessors $(6, 1)$ and $(2, 4)$, one unit to
the left of $P_1$ and $P_4$. The minimum $d_{\min} = 575$ is attained at
$P_1 = (7, 1)$ (green).}
\label{fig:segments}
\end{figure}

\begin{theorem}\label{thm:candidates}
Assume $B \ge 1$. Then
\[
  d_{\min}(C_{\alpha,Y}) = \min_{a_2 \in \mathcal{C}} \widetilde L(a_2),
  \qquad\text{where}\quad
  \mathcal{C} := \{0,\ B\} \cup \{\, j - 1 : j \in \operatorname{Jump} \,\}.
\]
In particular, $\#\mathcal{C} \le k_2 \lceil B/w_1 \rceil + 2$.
\end{theorem}

\begin{proof}
By \eqref{eq:dmin-1var}, it suffices to show that for every
$0 \le a_2 \le B$ there is $c \in \mathcal{C}$ with $\widetilde L(c) \le \widetilde L(a_2)$.

\emph{The set $J_0$.} For $0 \le a_2 \le j_1 - 1$ every step equals $M$, so
$N_{a_2} = N_0 - M a_2$, and
\[
  \widetilde L(a_2) = (d_1 - N_0 + M a_2)(d_2 - a_2).
\]
This is a strictly concave quadratic polynomial in $a_2$ (with leading
coefficient $-M < 0$), so its minimum over the integers of $[0, j_1 - 1]$ is
attained at $a_2 = 0$ or $a_2 = j_1 - 1$, both of which belong to
$\mathcal{C}$.

\emph{The sets $J_h$, $1 \le h \le p$.} Restricting $L$ to the line through
the points of $J_h$ gives, for real $a_2 \in [j_h - 1,\, j_{h+1} - 1]$,
\[
  Q_h(a_2) := \bigl(d_1 - N_{j_h} + M(a_2 - j_h)\bigr)(d_2 - a_2),
\]
again a strictly concave quadratic polynomial. For
$j_h \le a_2 \le j_{h+1} - 1$ we have $Q_h(a_2) = \widetilde L(a_2)$, hence
\[
  \widetilde L(a_2) \ \ge\ \min\bigl\{ Q_h(j_h - 1),\ Q_h(j_{h+1} - 1) \bigr\}.
\]
The right end is a boundary point: $Q_h(j_{h+1} - 1) = \widetilde L(j_{h+1} - 1)$,
and $j_{h+1} - 1$ is either a predecessor (if $h < p$) or equal to $B$
(if $h = p$); in both cases it belongs to $\mathcal{C}$. The left end is the
adjusted predecessor, which lies one unit to the left of $P_{j_h - 1}$:
\[
  Q_h(j_h - 1) = \bigl(d_1 - N_{j_h - 1} + 1\bigr)(d_2 - j_h + 1)
  \ >\ \bigl(d_1 - N_{j_h - 1}\bigr)(d_2 - j_h + 1) = \widetilde L(j_h - 1).
\]
Therefore
$\widetilde L(a_2) \ge \min\{\widetilde L(j_h - 1),\, \widetilde L(j_{h+1} - 1)\}$, and both
arguments belong to $\mathcal{C}$.

Since $J_0, J_1, \dots, J_p$ cover all boundary points, the minimum of $\widetilde L$
is attained on $\mathcal{C}$. The bound on $\#\mathcal{C}$ follows from
Corollary~\ref{cor:count}.
\end{proof}

\begin{remark}\label{rem:no-jumps}
If there are no jumping points, Theorem~\ref{thm:candidates} gives
$d_{\min}(C_{\alpha,Y}) = \min\{\widetilde L(0), \widetilde L(B)\}$. Note, however,
that the hypotheses of Theorem~\ref{thm:monotone} do not exclude jumping
points: in Example~\ref{ex:monotone} the values $N_0, \dots, N_3$ are
$8, 6, 4, 1$, so $3$ is a jumping point.
\end{remark}

\subsection{Periodicity}

The jumping points repeat with period $w_1$ (Lemma~\ref{lem:classes}). In
fact the whole set of boundary points is periodic: since $w_2$ is an integer,
\begin{equation}\label{eq:periodic}
  N_{a_2 + w_1} = \Bigl\lfloor \frac{\alpha - w_2 a_2}{w_1} - w_2 \Bigr\rfloor
  = N_{a_2} - w_2,
  \quad\text{i.e.}\quad
  P_{a_2 + w_1} = P_{a_2} + (-w_2,\ w_1),
\end{equation}
whenever $0 \le a_2 \le a_2 + w_1 \le B$. Hence the candidates of
Theorem~\ref{thm:candidates} that belong to the same residue class modulo
$w_1$ lie on one line, parallel to the line $w_1 a_1 + w_2 a_2 = \alpha$. Along
such a line the function $L$ is again concave, and this allows us to discard
all candidates except those in the first and the last period.

\begin{theorem}\label{thm:periodic}
Assume $B \ge 1$, and let
\[
  \mathcal{C}' := \{0,\ B\} \ \cup\
  \bigl\{\, j - 1 \ :\ j \in \operatorname{Jump},\ \ j - 1 < w_1
  \ \text{ or }\ j - 1 > B - w_1 \,\bigr\}.
\]
Then
\[
  d_{\min}(C_{\alpha,Y}) = \min_{a_2 \in \mathcal{C}'} \widetilde L(a_2),
  \qquad\text{and}\qquad
  \#\mathcal{C}' \le 2 k_2 + 2 .
\]
In particular, the number of candidates does not depend on $B$.
\end{theorem}

\begin{proof}
By Theorem~\ref{thm:candidates}, the minimum of $\widetilde L$ is attained at some
$y \in \mathcal{C}$. If $y \in \{0, B\}$ there is nothing to prove, so assume
that $y = j - 1$ with $j \in \operatorname{Jump}$.

Consider all $a_2 \in \{0, \dots, B\}$ with $a_2 \equiv y \pmod{w_1}$, say
$y_0 < y_0 + w_1 < \dots < y_0 + m w_1$, where $y_0 < w_1$ and
$y_0 + m w_1 > B - w_1$. By \eqref{eq:periodic}, the points
$P_{y_0}, P_{y_0 + w_1}, \dots, P_{y_0 + m w_1}$ lie on one line, at equal
distances. Along this line,
\[
  L\bigl(P_{y_0} + \tau(-w_2, w_1)\bigr)
  = \bigl(d_1 - N_{y_0} + \tau w_2\bigr)\bigl(d_2 - y_0 - \tau w_1\bigr)
\]
is a strictly concave quadratic polynomial in $\tau$ (with leading
coefficient $-w_1 w_2 < 0$). Hence the minimum of $\widetilde L$ over
$\{y_0, y_0 + w_1, \dots, y_0 + m w_1\}$ is attained at $y_0$ or at
$y_0 + m w_1$, and so one of these two values is also a minimizer of $\widetilde L$.

It remains to check that $y_0$ and $y_0 + m w_1$ belong to $\mathcal{C}'$.
Since $y + 1$ is a jumping point and $y_0 + 1 \equiv y + 1 \pmod{w_1}$ with
$y_0 + 1 \ge 1$, Lemma~\ref{lem:classes} shows that $y_0 + 1$ is a jumping
point; as $y_0 < w_1$, we get $y_0 \in \mathcal{C}'$. Similarly, if
$y_0 + m w_1 + 1 \le B$, then $y_0 + m w_1 + 1$ is a jumping point and
$y_0 + m w_1 > B - w_1$, so $y_0 + m w_1 \in \mathcal{C}'$; otherwise
$y_0 + m w_1 = B \in \mathcal{C}'$.

Finally, by Lemma~\ref{lem:classes}, each of the $k_2$ classes contributes at
most one predecessor in $\{0, \dots, w_1 - 1\}$ and at most one in
$\{B - w_1 + 1, \dots, B\}$, which gives $\#\mathcal{C}' \le 2k_2 + 2$.
\end{proof}

\begin{corollary}\label{cor:k2-one}
If $k_2 = 1$, then all predecessors lie on one line, and
\[
  d_{\min}(C_{\alpha,Y}) = \min\bigl\{ \widetilde L(0),\ \widetilde L(j_1 - 1),\
  \widetilde L(j_p - 1),\ \widetilde L(B) \bigr\},
\]
where $j_1$ and $j_p$ are the smallest and the largest jumping points (if
there are no jumping points, the minimum is $\min\{\widetilde L(0), \widetilde L(B)\}$).
\end{corollary}

\begin{proof}
If $k_2 = 1$, there is only one residue class in Lemma~\ref{lem:classes}, so
the argument in the proof of Theorem~\ref{thm:periodic} applies to all
predecessors at once: they lie on one line, and the minimum over them is
attained at the first or at the last one.
\end{proof}

\subsection{Examples}

The examples of this paper were checked with the SageMath code mentioned in
the introduction. For a degenerate torus, or for a grid of arbitrary sizes
$d_1, d_2$, and for all $w_1$, $w_2$ and $\alpha$, it computes
$d_{\min}(C_{\alpha,Y})$ following the Main Theorem, evaluating
$\widetilde L$ only at the candidates of Corollary~\ref{cor:min-candidates}.
It also contains brute-force routines that check the examples of this paper
and the Main Theorem on arbitrary grids.

\begin{table}[ht]

\centering
\caption{Examples in which none of the results of
Section~\ref{sec:cases} applies. The column $\mathcal{C}'$ lists the
candidates of Theorem~\ref{thm:periodic}.}
\label{tab:jumping}
\small
\setlength{\tabcolsep}{4pt}
\begin{tabular}{cccccc}
\hline
$(q; w_1, w_2; \alpha)$ & $(d_1, d_2)$ & $B$ & Jump & $\mathcal{C}'$ & Minimizer \\
\hline
$(97; 3, 4; 25)$   & $(32, 24)$ & $6$  & $\{2, 5\}$         & $\{0, 1, 4, 6\}$   & $a_2 = 1$, $d_{\min} = 575$ \\
$(31; 8, 9; 34)$   & $(15, 10)$ & $3$  & $\{3\}$            & $\{0, 2, 3\}$      & $a_2 = 2$, $d_{\min} = 104$ \\
$(157; 3, 4; 50)$  & $(52, 39)$ & $12$ & $\{3, 6, 9, 12\}$  & $\{0, 2, 11, 12\}$ & $a_2 = 11$, $d_{\min} = 1400$ \\
\hline
\end{tabular}
\end{table}

In all three examples of Table~\ref{tab:jumping} the minimum is attained at
the predecessor of a jumping point, not at an endpoint. In the third example,
Theorem~\ref{thm:candidates} gives the six candidates $\{0, 2, 5, 8, 11, 12\}$;
the predecessors $2, 5, 8, 11$ lie on one line, and
Theorem~\ref{thm:periodic} discards $5$ and $8$. Indeed, along this line the
values of $\widetilde L$ are $1406, 1428, 1426, 1400$. The second example is
the example of~\cite[Remark~5.2]{sahin2024codes}, where it was observed that
the extremum is attained at an interior point; by Theorem~\ref{thm:periodic},
it suffices to compare the three candidates $0, 2, 3$.

\begin{example}\label{ex:large}
Let $q = 20\,003\,000\,029$, $w_1 = 50\,000$, $w_2 = 100\,001$ and
$\alpha = 10\,000\,099\,999$. Then $d_1 = 5\,000\,750\,007$,
$d_2 = 200\,028$, $M = 2$, $k_2 = 1$, $r = 49\,999$ and
$B = \lfloor \alpha/w_2 \rfloor = 99\,999$. By Lemma~\ref{lem:jump-mod}, $j$ is
a jumping point if and only if $j \equiv r + 1 \equiv 0 \pmod{50\,000}$, so the
only jumping point in $\{1, \dots, B\}$ is $j = 50\,000$. Since $k_2 = 1$,
Corollary~\ref{cor:k2-one} shows that the minimum of $\widetilde L$ is
attained at one of the three values
\[
  a_2 \in \{0,\ 49\,999,\ 99\,999\},
\]
whose number does not depend on $B$. The smallest of them is attained at $a_2 = B$, so
\[
  d_{\min}(C_{\alpha,Y}) = \widetilde L(B) = 500\,220\,022\,250\,145 .
\]
\end{example}

% ------------------------------------------------------------------
\subsection{The natural slope}\label{sec:natural-slope}

\begin{remark}\label{rem:natural-slope}
By Corollary~\ref{cor:count}, among any $w_1$ consecutive steps exactly $k_2$
are equal to $M + 1$ and $w_1 - k_2$ are equal to $M$. Thus, when
$k_2 \le w_1/2$, the \emph{natural slope} of the boundary points is
$M$ and the steps $M + 1$ are the exceptions; this is the situation in which
Theorems~\ref{thm:candidates} and \ref{thm:periodic} are most efficient. When
$k_2 > w_1/2$, the natural slope is $M + 1$ and the exceptional steps are those
equal to $M$.

In the latter case it is more efficient to exchange the roles of $M$ and
$M + 1$. By Lemma~\ref{lem:jump-mod}, $\delta_j = M$ if and only if
$(\alpha - k_2 j) \bmod w_1 < w_1 - k_2$, that is, if and only if $j$ does not
lie in one of the $k_2$ residue classes of Lemma~\ref{lem:classes}. Hence the
set
\[
  \operatorname{Jump}^{c} := \{1, \dots, B\} \setminus \operatorname{Jump}
  = \{\, j \in \{1, \dots, B\} \ :\ \delta_j = M \,\}
\]
is the intersection of $\{1, \dots, B\}$ with the remaining $w_1 - k_2$
residue classes modulo $w_1$. If $k_2 = w_1 - 1$, then $\operatorname{Jump}^{c}$ is
contained in a single residue class, and Theorem~\ref{thm:k2-closed} gives a
closed formula.
\end{remark}

\begin{theorem}\label{thm:natural-slope}
Assume $B \ge 1$. Then
\[
  d_{\min}(C_{\alpha,Y}) = \min_{a_2 \in \mathcal{C}^+} \widetilde L(a_2),
  \qquad\text{where}\quad
  \mathcal{C}^+ := \{0,\ B\} \cup \operatorname{Jump}^{c}.
\]
Moreover, $d_{\min}(C_{\alpha,Y}) = \min_{a_2 \in \mathcal{C}^{+\prime}}
\widetilde L(a_2)$, where
\[
  \mathcal{C}^{+\prime} := \{0,\ B\} \ \cup\
  \bigl\{\, j \in \operatorname{Jump}^{c} \ :\ j \le w_1 \ \text{ or }\
  j > B - w_1 \,\bigr\},
\]
and $\#\mathcal{C}^{+\prime} \le 2(w_1 - k_2) + 2$.
\end{theorem}

\begin{proof}
Let $i_1 < \dots < i_t$ be the elements of $\operatorname{Jump}^{c}$, and put
$i_0 := 0$ and $i_{t+1} := B + 1$. Fix $0 \le h \le t$ and an integer $a_2$
with $i_h \le a_2 \le i_{h+1} - 1$. Every step $\delta_b$ with
$i_h < b \le i_{h+1} - 1$ equals $M + 1$, so
$N_{a_2} = N_{i_h} - (M+1)(a_2 - i_h)$ and $\widetilde L(a_2) = Q_h(a_2)$, where
\[
  Q_h(x) := \bigl(d_1 - N_{i_h} + (M + 1)(x - i_h)\bigr)(d_2 - x)
\]
is a strictly concave quadratic polynomial in $x$.

If $h = t$, the integers $i_t, \dots, B$ form an interval whose end points
$i_t$ and $B$ belong to $\mathcal{C}^+$ (recall $i_0 = 0$), so
$\widetilde L(a_2) \ge \min\{\widetilde L(i_t), \widetilde L(B)\}$ by concavity.

If $h < t$, we extend the segment \emph{forward} by one step of length $M + 1$.
Since $N_{i_{h+1} - 1} = N_{i_h} - (M+1)(i_{h+1} - 1 - i_h)$ and
$\delta_{i_{h+1}} = M$, that is, $N_{i_{h+1}} = N_{i_{h+1} - 1} - M$, we get
\[
\begin{aligned}
  Q_h(i_{h+1})
  &= \bigl(d_1 - N_{i_{h+1} - 1} + M + 1\bigr)(d_2 - i_{h+1}) \\
  &= \bigl(d_1 - N_{i_{h+1}} + 1\bigr)(d_2 - i_{h+1})
  \ >\ \widetilde L(i_{h+1}),
\end{aligned}
\]
where we used $d_2 - i_{h+1} \ge d_2 - B \ge 1$. In other words, the extended
point $(N_{i_{h+1}} - 1,\, i_{h+1})$ lies one unit to the left of
$P_{i_{h+1}}$. By concavity of $Q_h$ on $[i_h, i_{h+1}]$,
\[
  \widetilde L(a_2) = Q_h(a_2)
  \ \ge\ \min\bigl\{ Q_h(i_h),\ Q_h(i_{h+1}) \bigr\}
  \ \ge\ \min\bigl\{ \widetilde L(i_h),\ \widetilde L(i_{h+1}) \bigr\},
\]
and $i_h, i_{h+1} \in \mathcal{C}^+$. Since the ranges
$[i_h, i_{h+1} - 1]$, $0 \le h \le t$, cover $\{0, \dots, B\}$, this proves the
first statement.

For the second statement, let $y \in \mathcal{C}^+$ be a minimizer of
$\widetilde L$; if $y \in \{0, B\}$ there is nothing to prove, so let
$y \in \operatorname{Jump}^{c}$. The elements of $\{1, \dots, B\}$ congruent to $y$
modulo $w_1$ are $y_0 < y_0 + w_1 < \dots < y_0 + m w_1$ with
$1 \le y_0 \le w_1$ and $y_0 + m w_1 > B - w_1$, and all of them belong to
$\operatorname{Jump}^{c}$, since $\operatorname{Jump}^{c}$ is a union of residue
classes intersected with $\{1, \dots, B\}$. As in the proof of
Theorem~\ref{thm:periodic}, by \eqref{eq:periodic} the function
$\tau \mapsto \widetilde L(y_0 + \tau w_1)$ is the restriction of a strictly concave
quadratic polynomial, so its minimum over $\{0, \dots, m\}$ is attained at
$\tau = 0$ or $\tau = m$. Both $y_0$ and $y_0 + m w_1$ belong to
$\mathcal{C}^{+\prime}$. Finally, each of the $w_1 - k_2$ residue classes
contributes at most one element of $\{1, \dots, w_1\}$ and at most one element
of $\{B - w_1 + 1, \dots, B\}$, which gives
$\#\mathcal{C}^{+\prime} \le 2(w_1 - k_2) + 2$.
\end{proof}

\begin{corollary}\label{cor:min-candidates}
The minimum distance $d_{\min}(C_{\alpha,Y})$ is attained among at most
\[
  2 \min\{k_2,\ w_1 - k_2\} + 2
\]
explicitly given candidates, namely the set $\mathcal{C}'$ of
Theorem~\ref{thm:periodic} if $k_2 \le w_1 - k_2$, and the set
$\mathcal{C}^{+\prime}$ of Theorem~\ref{thm:natural-slope} otherwise.
\end{corollary}

\begin{proof}
This follows from Theorems~\ref{thm:periodic} and~\ref{thm:natural-slope}.
\end{proof}

\begin{example}\label{ex:natural-slope}
Let $(q; w_1, w_2; \alpha) = (241; 5, 8; 83)$. Then $d_1 = 48$, $d_2 = 30$,
$M = 1$, $k_2 = 3 > w_1/2$ and $B = 10$, and $\alpha \le w_1(d_1 - 1)$. The
values of $N_{a_2}$ and $\widetilde L(a_2)$ are as follows:
\begin{center}
\small
\setlength{\tabcolsep}{4pt}
\begin{tabular}{c|ccccccccccc}
$a_2$ & 0 & 1 & 2 & 3 & 4 & 5 & 6 & 7 & 8 & 9 & 10 \\ \hline
$N_{a_2}$ & 16 & 15 & 13 & 11 & 10 & 8 & 7 & 5 & 3 & 2 & 0 \\
$\widetilde L(a_2)$ & 960 & 957 & 980 & 999 & 988 & 1000 & 984 & 989 & 990 & 966 & 960
\end{tabular}
\end{center}
Six of the ten steps equal $M + 1 = 2$, and
$\operatorname{Jump}^{c} = \{1, 4, 6, 9\}$. Theorem~\ref{thm:periodic} gives the
eight candidates $\{0, 1, 2, 4, 6, 7, 9, 10\}$, whereas
Theorem~\ref{thm:natural-slope} gives the six candidates
$\{0, 1, 4, 6, 9, 10\}$. The minimum $d_{\min} = \widetilde L(1) = 957$ is
attained at the interior point $(15, 1)$; both endpoints give the larger value
$\widetilde L(0) = \widetilde L(B) = 960$, and none of the results of
Section~\ref{sec:cases} applies.
\end{example}

\subsection{A closed formula for $k_2 \in \{1, w_1 - 1\}$ and proof of the Main Theorem}
\label{sec:k2-closed}

If $k_2 = 1$ or $k_2 = w_1 - 1$, all candidates lie in a single residue class,
namely the rows in which the line $w_1 a_1 + w_2 a_2 = \alpha$ passes through a
lattice point. Recall the continuous counterpart
$g(a_2) = \bigl(d_1 - \frac{\alpha - w_2 a_2}{w_1}\bigr)(d_2 - a_2)$ of
$\widetilde L$ from Section~\ref{sec:cases}.

\begin{theorem}\label{thm:k2-closed}
Assume $B \ge 1$ and $k_2 \in \{1, w_1 - 1\}$. Let $s \in \{0, \dots, w_1 - 1\}$
be defined by
\[
  s \equiv r \pmod{w_1} \ \text{ if } k_2 = 1,
  \qquad
  s \equiv -r \pmod{w_1} \ \text{ if } k_2 = w_1 - 1
\]
(for $w_1 = 2$ both definitions agree). Then $w_1 \mid \alpha - w_2 a_2$ if and
only if $a_2 \equiv s \pmod{w_1}$. If $s > B$, then
$d_{\min}(C_{\alpha,Y}) = \min\{\widetilde L(0), \widetilde L(B)\}$. Otherwise, let
$s^+ := s + w_1 \lfloor (B - s)/w_1 \rfloor$ be the largest integer
$\le B$ congruent to $s$ modulo $w_1$; then
\[
  d_{\min}(C_{\alpha,Y}) = \min\Bigl\{\,
  d_2\Bigl(d_1 - \Bigl\lfloor \frac{\alpha}{w_1} \Bigr\rfloor\Bigr),\
  (d_2 - B)\Bigl(d_1 - \Bigl\lfloor \frac{\alpha - w_2 B}{w_1} \Bigr\rfloor\Bigr),\
  g(s),\ g(s^+) \,\Bigr\},
\]
where $g(s)$ and $g(s^+)$ are integers, since $(\alpha - w_2 s)/w_1$ and
$(\alpha - w_2 s^+)/w_1$ are integers.
\end{theorem}

\begin{proof}
Since $w_2 \equiv k_2 \equiv \pm 1 \pmod{w_1}$, we have
$\alpha - w_2 a_2 \equiv r - a_2$ if $k_2 = 1$ and
$\alpha - w_2 a_2 \equiv r + a_2$ if $k_2 = w_1 - 1$, which proves the first
assertion. Let $S := \{a_2 \in \{0, \dots, B\} : a_2 \equiv s \pmod{w_1}\}$. By
\eqref{eq:L-ge-g}, $\widetilde L(a_2) = g(a_2)$ for $a_2 \in S$.

If $k_2 = 1$, then $k_2^{-1} = 1$, and by Lemma~\ref{lem:classes} the jumping
points are the integers $j \equiv r + 1 \pmod{w_1}$, so all predecessors $j - 1$
lie in $S$; by Theorem~\ref{thm:candidates},
$d_{\min}(C_{\alpha,Y}) = \min_{\{0, B\} \cup S} \widetilde L$. If
$k_2 = w_1 - 1$, then by Lemma~\ref{lem:jump-mod}, $\delta_j = M$ if and only
if $(\alpha + j) \bmod w_1 < 1$, that is, $j \equiv -r \pmod{w_1}$, so
$\operatorname{Jump}^{c} \subseteq S$; by Theorem~\ref{thm:natural-slope},
$d_{\min}(C_{\alpha,Y}) = \min_{\{0, B\} \cup S} \widetilde L$ again. Here we used
that every value of $\widetilde L$ is at least $d_{\min}(C_{\alpha,Y})$, by
\eqref{eq:dmin-1var}.

If $s > B$, then $S = \emptyset$. Otherwise
$S = \{s, s + w_1, \dots, s^+\}$, and, as in the proof of
Theorem~\ref{thm:periodic}, by \eqref{eq:periodic} the restriction of
$\widetilde L$ to $S$ is the restriction of a strictly concave quadratic
polynomial in $\tau$, where $a_2 = s + \tau w_1$. Hence its minimum over $S$ is
attained at $s$ or at $s^+$. Substituting
$\widetilde L(0) = d_2(d_1 - \lfloor \alpha/w_1 \rfloor)$ and
$\widetilde L(B) = (d_2 - B)(d_1 - \lfloor (\alpha - w_2 B)/w_1 \rfloor)$
completes the proof.
\end{proof}

\begin{remark}\label{rem:k2-closed}
\begin{enumerate}
  \item Geometrically, Theorem~\ref{thm:k2-closed} says that the minimum of
  $L$ is attained at $(A, 0)$, at the right-most point $P_B$ of the top row,
  or at the first or the last lattice point of $\operatorname{Red}(\alpha)$ on
  the line $w_1 a_1 + w_2 a_2 = \alpha$; the points $P_s$ and $P_{s^+}$ lie in
  $\operatorname{Red}(\alpha)$ because $N_s \le A \le d_1 - 1$ and
  $s^+ \le B \le d_2 - 1$.
  \item If $w_1 \in \{2, 3\}$, then necessarily $k_2 \in \{1, w_1 - 1\}$.
  Together with Lemma~\ref{lem:gcd}, this gives a closed
  formula for the minimum distance $d_{\min}(C_{\alpha,Y})$ whenever
  $w_1 / \gcd(w_1, w_2) \le 3$ (for $w_1 \mid w_2$, by
  Proposition~\ref{prop:w1-one-general}).
  \item All examples of Table~\ref{tab:jumping} and Example~\ref{ex:large} have
  $k_2 = 1$, and Theorem~\ref{thm:k2-closed} gives exactly the candidate sets
  listed there: $(s, s^+) = (1, 4)$, $(2, 2)$ and $(2, 11)$ in
  Table~\ref{tab:jumping}, and $s = s^+ = 49\,999$ in Example~\ref{ex:large}.
  For $(q; w_1, w_2; \alpha) = (121; 3, 5; 26)$ we have $(d_1, d_2) = (40, 24)$,
  $B = 5$, $k_2 = w_1 - 1 = 2$ and $r = 2$, so $s = 1$ and $s^+ = 4$, and
  Theorem~\ref{thm:k2-closed} gives the candidates $\{0, 1, 4, 5\}$. The
  minimum $d_{\min}(C_{\alpha,Y}) = g(1) = 759$ is attained at the interior
  point $a_2 = 1$, whereas $\widetilde L(0) = 768$ and $\widetilde L(B) = 760$.
\end{enumerate}
\end{remark}

We can now prove the Main Theorem.

\begin{proof}[Proof of the Main Theorem]
Parts (a) and (b) are Proposition~\ref{prop:trivial} and
Theorem~\ref{thm:large}. Let $\alpha < w_1(d_1 - 1)$. By
Lemma~\ref{lem:gcd}, the polygon $\operatorname{Red}(\alpha)$, the integer $B$
and the values $\widetilde L(a_2)$ do not change when $(w_1, w_2, \alpha)$ is
replaced by $(w_1', w_2', \alpha')$ on the same grid, and
$\alpha' < w_1'(d_1 - 1)$; moreover $\gcd(w_1', w_2') = 1$. Hence we may apply
the results of Sections~\ref{sec:cases} and~\ref{sec:jumping} to
$(w_1', w_2', \alpha')$. If $B = 0$, then $\operatorname{Red}(\alpha)$
consists of the single row $a_2 = 0$, and \eqref{eq:dmin-1var} gives
$d_{\min}(C_{\alpha,Y}) = \widetilde L(0)$. If $w_1 \mid w_2$, then
$w_1' = 1$ and $\widetilde L(a_2) = (d_1 - \alpha' + w_2' a_2)(d_2 - a_2)$, so
Proposition~\ref{prop:w1-one-general}, applied to $(1, w_2', \alpha')$, gives
$d_{\min}(C_{\alpha,Y}) = \min\{\widetilde L(0), \widetilde L(B)\}$. This
proves (c). Otherwise $w_1' \ge 2$, the hypotheses of
Section~\ref{sec:jumping} hold for $(w_1', w_2', \alpha')$, and (d) follows from
Corollary~\ref{cor:min-candidates} and Theorem~\ref{thm:k2-closed}. Finally,
since $w_1 = g w_1'$ and $w_2 = g w_2'$, we have $k_2 = g k_2'$, so
$k_2' \in \{1, w_1' - 1\}$ if and only if $k_2 \in \{g, w_1 - g\}$; moreover
$k_2' \in \{1, w_1' - 1\}$ holds whenever $w_1' \le 3$
(Remark~\ref{rem:k2-closed}).
\end{proof}

\section{Concluding Remarks}\label{sec:conclusion}

The Main Theorem describes the minimum distance of the codes $C_{\alpha,Y}$
for all weights and degrees.We mention natural questions about higher dimensions that are left open. For weighted Reed--Muller codes on grids
  $A_1 \times \dots \times A_n$ with $n \ge 3$, in particular for degenerate
  tori in $\mathbb{P}(1, w_1, \dots, w_n)$, the minimum distance is again the
  minimum of $\prod_{i=1}^n (d_i - a_i)$ over the lattice points of a reduced
  polytope~\cite[Proposition~4]{geil2013weighted}.
  It would be interesting to extend the jumping points and the candidate sets
  of Section~\ref{sec:jumping} to this setting. 

Finally, by Remark~\ref{rem:parameters} and the Main Theorem, the parameters
\[
  \bigl[\, d_1 d_2,\ |\operatorname{Red}(\alpha)|,\ d_{\min}(C_{\alpha,Y}) \,\bigr]
\]
of the codes $C_{\alpha,Y}$ are explicit. We have not compared them with the
best known linear codes. We note, however, that Geil and Thomsen showed that
weighted Reed--Muller codes on grids $S_1 \times S_2$ with $|S_1| \ne |S_2|$
and suitably chosen weights can have better parameters than Reed--Muller codes
on square grids of the same length~\cite[Section~3]{geil2013weighted}. For
integer weights, the Main Theorem gives the exact minimum distance of these
codes.

\section*{Acknowledgements}

The authors used an AI assistant (Claude, Anthropic) during the preparation of
this paper for language editing, for comparisons with the literature, for
computer checks of the results and examples, and some of the proofs.

\bibliographystyle{plain} 
\bibliography{references}

\end{document}